\documentclass[11pt,a4paper]{article}
\usepackage[utf8]{inputenc}
\usepackage[T1]{fontenc}
\usepackage{amsmath,amssymb,amsthm,mathtools}
\usepackage[margin=2.5cm]{geometry}
\usepackage{booktabs,enumitem,nicefrac,microtype,lmodern}
\usepackage{xcolor}
\usepackage{tikz}
\usetikzlibrary{positioning,arrows.meta,decorations.pathreplacing}
\usepackage[numbers,sort&compress]{natbib}
\usepackage[colorlinks=true,linkcolor=blue!60!black,citecolor=blue!60!black,urlcolor=blue!60!black]{hyperref}

\numberwithin{equation}{section}
\mathtoolsset{showonlyrefs}
\newtheorem{theorem}{Theorem}[section]

\newtheorem{lemma}[theorem]{Lemma}
\newtheorem{corollary}[theorem]{Corollary}
\theoremstyle{definition}
\newtheorem{remark}[theorem]{Remark}

\setlist[enumerate]{label=(\roman*),leftmargin=2.2em}

\newcommand{\E}{\mathbb{E}}
\renewcommand{\P}{\mathbb{P}}
\newcommand{\R}{\mathbb{R}}
\newcommand{\N}{\mathbb{N}}
\newcommand{\F}{\mathcal{F}}
\newcommand{\Fb}{\mathbb{F}}
\newcommand{\1}{\mathbf{1}}
\newcommand{\Leb}{\mathrm{Leb}}
\newcommand{\lsig}{\underline{\sigma}}
\newcommand{\usig}{\overline{\sigma}}
\newcommand{\sgn}{\operatorname{sgn}}
\newcommand{\Phib}{\bar{\Phi}}
\newcommand{\fl}[1]{\lfloor #1\rfloor_{h}}
\newcommand{\dd}{\,\mathrm{d}}
\newcommand{\cE}{\mathcal{E}}
\newcommand{\cI}{\mathcal{I}}
\newcommand{\ct}{\mathfrak{t}}
\newcommand{\Sfr}{\mathcal{S}_{\mathrm{fr}}}
\newcommand{\Sct}{\mathcal{S}_{\mathrm{ct}}}
\newcommand{\Sinc}{\mathcal{S}_{\mathrm{inc}}}

\title{\textbf{The logarithmic strong convergence rate \\ of the Euler--Maruyama scheme for \\
SDEs with discontinuous diffusion is sharp}}
\author{Sara Mazzonetto$^{1}$ and Diyora Salimova$^{2}$\\[3mm]
    \small $^1$ Universit\'e de Lorraine, CNRS, IECL, F-54000 Nancy, France;\\
    \small e-mail: \texttt{sara.mazzonetto@univ-lorraine.fr}\\
    \small $^2$ Mathematical Institute, University of Freiburg, Freiburg, Germany;\\
    \small e-mail: \texttt{diyora.salimova@mathematik.uni-freiburg.de}}
\date{\today}

\begin{document}
\maketitle

\begin{abstract}
We consider one-dimensional stochastic differential equations with discontinuous diffusion coefficients 
and study the strong convergence rate of the Euler--Maruyama scheme.
For equations with bounded, globally Lipschitz drift 
and bounded, uniformly positive, measurable diffusion coefficient
whose values are locally separated across an interface,
we prove a lower bound of order $1/\ln N$ for $\sup_{t\in[0,T]}\E[|X_t-Y_t^N|]$. 
Here $X$ can be any continuous adapted solution of the stochastic differential equation 
and $Y^N$ is the continuous-time Euler approximation with $N$ time steps, 
driven by the same Brownian motion.
We also give an explicit asymptotic lower bound in terms of the expected
local time of the solution at the interface. 
Combining our lower bound with known upper bounds, we establish
the sharpness of the logarithmic convergence rate for oscillating
Brownian motion and for the transformed Euler approximation
of skew Brownian motion. 
The proof relies on local times of interpolations between
the solution and its Euler approximation. 
\end{abstract}


\medskip



\section{Introduction}\label{sec:intro}
The Euler--Maruyama scheme is one of the classical methods for numerical approximation
of stochastic differential equations (SDEs). 
For globally Lipschitz coefficients, the Euler--Maruyama
scheme has strong order at least $1/2$ in the root-mean-square
sense~\cite{Mar55,KP92}. This order is sharp in general, as the example
$\dd X_t=X_t\,\dd W_t$, $X_0=1$, shows.
For scalar SDEs with discontinuous drift, strong error estimates for the
Euler--Maruyama scheme are available under suitable piecewise regularity
and non-degeneracy assumptions~\cite{MGY20}. For some such equations,
the optimal rate in mean absolute error for approximating the terminal value from $N$ observations
of the Brownian motion at deterministic times is
$N^{-3/4}$~\cite{MGY22,MGY23,Ell24}.

The situation differs when the \emph{diffusion} coefficient is discontinuous.
A basic example is oscillating Brownian motion (OBM), which solves the SDE
$\dd X_t=\sigma(X_t)\dd W_t$ with
\begin{equation}\label{eq:intro:obmdef}
\sigma(x)=\sigma_-\1_{(-\infty,\xi)}(x)
         +\sigma_+\1_{[\xi,\infty)}(x),
\qquad  x \in \R, \quad \sigma_-,\sigma_+>0,\quad\sigma_-\ne\sigma_+.
\end{equation}
Here the threshold $\xi$ may be any real number.
Ngo \& Taguchi~\cite[Theorem~2.4(ii)]{NT17} established $L^1$-error
upper bounds of order $1/\ln N$ for the Euler--Maruyama scheme in the case of bounded, integrable drift coefficients and
bounded, uniformly positive diffusion coefficients satisfying the so-called Nakao--Le Gall condition, 
provided that both coefficients satisfy suitable piecewise H\"older assumptions. 
Taguchi~\cite[Theorem~2.4]{Tag23} obtained logarithmic
upper bounds under more general regularity assumptions,
covering in particular diffusion coefficients of bounded
variation, and applied these results to SDEs involving
local time, including skew Brownian motion.
Related logarithmic estimates for
diffusion coefficients that are
H\"older continuous with the critical exponent $1/2$ had been proved earlier by Gy\"ongy \&
R\'asonyi~\cite{GR11}. 
In these logarithmic upper-bound results, the logarithm arises from the use of the
Yamada--Watanabe approximation of the absolute-value
function; see~\cite{YW71}.
It has remained unclear whether this logarithmic rate is
an intrinsic limitation of the Euler--Maruyama scheme
or an artefact of the proof technique.

We show that the logarithmic rate cannot in general be improved.
For any adapted solution under the assumptions below, a single non-zero
jump of the diffusion coefficient already forces a strong Euler
error of order at least $1/\ln N$, even for zero drift and a diffusion
coefficient which is constant on each side of the jump. The result is
specific to the Euler--Maruyama scheme: it does not imply that every approximation
method using finitely many Brownian observations is subject to the same
lower bound. Such information-based bounds constitute a different problem
(see, e.g.,~\cite{HHM19,MGY23}).

\paragraph{Standing assumptions and notation.} 
Throughout this paper, we use the following assumptions and notation.  
Let us fix a time horizon $T>0$, an initial value $x_0\in\R$, and a
threshold $\xi\in\R$. 
We assume that $\mu \colon \R\to[-B,B]$ is globally $L$-Lipschitz and that
$\sigma \colon \R\to[\lsig,\usig]$ is Borel measurable, with $B,L\ge0$ and $0<\lsig\le\usig$.
We also assume that there exist $\Delta,\rho>0$ such that
\begin{equation}\label{eq:intro:coeff}
 |\sigma(u)-\sigma(v)|\ge\Delta,
 \qquad \text{for all } \quad u\in(\xi-\rho,\xi), \ v\in[\xi,\xi+\rho).
\end{equation}
The parameter $\Delta$ quantifies the \emph{separation} of the
diffusion coefficient across the interface $\xi$, while $\rho$
determines the neighbourhood in which this separation holds.
Of these two parameters, only
 $\Delta$ appears explicitly in the asymptotic lower
bound of our main result, Theorem~\ref{thm:intro} below.

Let $(\Omega,\F,\P)$ be a complete probability space, equipped with a
right-continuous, complete filtration $\Fb= (\Fb_t)_{t\in[0,T]}$, and let $W$ be
a standard $\Fb$-Brownian motion. We consider \emph{any} continuous
$\Fb$-adapted solution $X$ of
\begin{equation}\label{eq:intro:sde}
 X_t=x_0+\int_0^t\mu(X_s)\dd s+\int_0^t\sigma(X_s)\dd W_s, \qquad t \in [0, T].
\end{equation}
Under our assumptions, weak existence and uniqueness in law hold (see, e.g.,~\cite[Chapter~5, Theorem~5.15]{KS91}).
For $N\ge1$, let $h=T/N$ and
$\lfloor t\rfloor_h=h\lfloor t/h\rfloor$ for $t\in[0,T]$.
The continuous Euler--Maruyama approximation $Y^N$ is defined by
\begin{equation}\label{eq:intro:em}
 Y^N_t=x_0+\int_0^t\mu(Y^N_{\lfloor s\rfloor_h})\dd s
             +\int_0^t\sigma(Y^N_{\lfloor s\rfloor_h})\dd W_s,
 \qquad t\in[0,T].
\end{equation}
Equivalently, $Y^N_0=x_0$ and, for $k \in \{0, \ldots, N-1\}$,  $ t \in [kh, (k+1)h]$ one has
\begin{equation}
Y^N_t=Y^N_{kh}+\mu(Y^N_{kh})(t-kh)
+\sigma(Y^N_{kh})(W_t-W_{kh}).    
\end{equation}
Let us denote by
\begin{equation}\label{eq:intro:err}
 \cE_N:=\sup_{t\in[0,T]}\E[|X_t-Y_t^N|]
\end{equation}
the \emph{Euler error}, and by $L_t^\xi(X)$ the
\emph{right local time} of $X$ accumulated at $\xi$ up to time $t$;
see Section~\ref{sec:setting} for its definition through
Tanaka's formula.

Finally, let $\Phib(x)=(2\pi)^{-1/2}\int_x^\infty e^{-u^2/2}\dd u$, $x \in \R$,
denote the standard Gaussian tail function.

\paragraph{Results.}
Our main result gives a lower bound for the Euler error
in terms of the expected local time of the solution
at the interface. We refer to Section~\ref{sec:proofs} below for its proof.

\begin{theorem}\label{thm:intro}
Under the standing assumptions, the following assertions hold.
\begin{enumerate}
\item\label{it:intro:lt} The expected local time $\ell_T:=\E[L_T^\xi(X)]$ satisfies
\begin{equation*}
\ell_T\ge\gamma(|x_0-\xi|)>0,
\end{equation*}
where the explicit positive function $\gamma$ is defined
in~\eqref{eq:gamma} in Section~\ref{sec:ito}.
\item\label{it:intro:liminf} The Euler error satisfies
\begin{equation*}
\liminf_{N\to\infty}(\ln N)\,\cE_N\ge \frac{\Delta^2\ell_T}{\usig^2(1+LT)}>0.
\end{equation*}
Consequently, there exists $c>0$, independent of $N$,
such that $\cE_N\ge c/\ln N$ for all $N\ge2$.
\item\label{it:intro:driftless} If $\mu=0$, then $\cE_N=\E[|X_T-Y_T^N|]$ for all $N\geq 1$, and $\ell_T=\E[|X_T-\xi|]-|x_0-\xi|$.
\end{enumerate}
\end{theorem}

Observe that, for every $p\ge1$, it holds 
\begin{equation*}
\sup_{t\in[0,T]}\left (\E[|X_t-Y^N_t|^p]\right )^{1/p}
\ge\cE_N,\qquad
\E\left[\sup_{t\in[0,T]}|X_t-Y^N_t|\right]\ge\cE_N.
\end{equation*}
Thus the lower bound also holds for these stronger errors. 

Combining the first two items of Theorem~\ref{thm:intro}
gives an explicit asymptotic lower bound in terms of the
model parameters, such as the coefficient bounds, $T$, and $|x_0-\xi|$. 
An explicit non-asymptotic lower bound for all sufficiently
large $N$ is given in Remark~\ref{rem:finite}.

The separation condition~\eqref{eq:intro:coeff} is local
and does not require the existence of one-sided limits.
If the diffusion coefficient has several discontinuities,
it suffices that the separation condition holds at one
of them. 
In particular, if $\sigma$ admits distinct one-sided limits
at $\xi$, then condition~\eqref{eq:intro:coeff} holds
for some $\Delta,\rho>0$, possibly after reflection
about $\xi$, depending on the value of $\sigma(\xi)$.

Indeed, suppose that the separation
condition holds instead for all $u\in(\xi-\rho,\xi]$
and $v\in(\xi,\xi+\rho)$.
Setting $R(x)=2\xi-x$ and
\begin{equation*}
 \widetilde X=R(X),\qquad \widetilde W=-W,\qquad
 \widetilde\mu=-\mu\circ R,\qquad
 \widetilde\sigma=\sigma\circ R,
\end{equation*}
the transformed coefficients satisfy the standing assumptions
with the same constants, and the corresponding Euler
approximation is $\widetilde Y^N=R(Y^N)$.
Moreover, the Euler error is unchanged and
$L_T^\xi(\widetilde X)=L_T^\xi(X)$, since the right and left
local times of $X$ coincide (see Section~\ref{sec:setting}).
Hence the lower bounds of Theorem~\ref{thm:intro} remain valid.

Let us recall that the Nakao--Le Gall condition (see, e.g.,~\cite{LeG84}) requires the
existence of a bounded non-decreasing function $f \colon \R\to\R$
such that
\begin{equation*}
|\sigma(x)-\sigma(y)|^2\le |f(x)-f(y)|,
\qquad x,y\in\R.
\end{equation*}
This condition is used to establish
pathwise uniqueness for one-dimensional SDEs with
irregular diffusion coefficients. 
Our main theorem does not require this condition, nor does
it require pathwise uniqueness. The lower bound holds for
any continuous adapted solution of~\eqref{eq:intro:sde}.

Combining our lower bound with the upper bound of
Taguchi~\cite[Theorem~2.4(ii)]{Tag23}, we obtain
the following sharp convergence rate.

\begin{corollary}\label{cor:intro}
Under the assumptions of Theorem~\ref{thm:intro}, suppose additionally
that $\mu$ and $\sigma$ are of bounded variation. Then there exist  constants
$c,C>0$ (independent of $N$) such that
\begin{equation*}
\frac{c}{\ln N}\le\cE_N\le\frac{C}{\ln N},\qquad N\ge2.
\end{equation*}
\end{corollary}

\begin{corollary}\label{cor:obm}
Let $T,\sigma_-,\sigma_+\in(0,\infty)$ with $\sigma_-\ne\sigma_+$,
and let $\xi,x_0\in\R$. 
Let $X$ be the oscillating Brownian motion starting at $x_0$ with diffusion
coefficient \eqref{eq:intro:obmdef}, and let
$Y^N$ be its continuous-time Euler--Maruyama approximation.
The following assertions hold with the choices $\lsig=\min\{\sigma_-,\sigma_+\}$,
$\usig=\max\{\sigma_-,\sigma_+\}$, and
$\Delta=|\sigma_+-\sigma_-|$. 
\begin{enumerate}
\item\label{it:obm:1} There are $c,C>0$ such that, for all $N\ge2$,
\begin{equation*}
\frac{c}{\ln N}\le\E[|X_T-Y^N_T|]
=\sup_{t\in[0,T]}\E[|X_t-Y^N_t|]\le\frac{C}{\ln N}.
\end{equation*}
\item\label{it:obm:2} The asymptotic lower bound satisfies
\begin{equation*}
\begin{split}
\liminf_{N\to\infty} & \left( (\ln N)\E[|X_T-Y^N_T|] \right)
\ge\frac{\Delta^2}{\usig^2}
   \left (\E[|X_T-\xi|]-|x_0-\xi|\right )\\
&\ge\frac{\Delta^2}{\usig^2}\max\left\{
\lsig\sqrt{\frac{2T}{\pi}}-2|x_0-\xi|,\;
2\lsig\sqrt{\frac{T}{\pi}}\,
\Phib\left (\frac{\sqrt2|x_0-\xi|}{\lsig\sqrt T}\right )\right\}>0.
\end{split}
\end{equation*}
\item\label{it:obm:3} If $x_0=\xi$, the expectation in Item~\ref{it:obm:2}
can be computed explicitly, yielding
\begin{equation*}
\E[|X_T-\xi|]=\frac{2\sigma_-\sigma_+}{\sigma_-+\sigma_+}
\sqrt{\frac{2T}{\pi}},\quad \text{ and } \quad 
\liminf_{N\to\infty} \left( (\ln N)\E[|X_T-Y^N_T|] \right)
\ge\frac{\Delta^2}{\usig^2}
\frac{2\sigma_-\sigma_+}{\sigma_-+\sigma_+}\sqrt{\frac{2T}{\pi}}.
\end{equation*}
\end{enumerate}
\end{corollary}

For oscillating Brownian motion, we also provide
in Remark~\ref{rem:polybound} a direct proof of a
weaker polynomial lower bound for the $L^2$-error,
based on It\^o's isometry and crossing probabilities
near the interface.

Finally, we obtain logarithmic lower bounds for transformed
Euler approximations of skew diffusions, including skew Brownian motion, and establish
the sharpness of the logarithmic convergence rate under additional assumptions.
The precise statement and its proof are given in
Section~\ref{subsec:skew}.

Examples of  SDEs with smooth
 coefficients for which strong approximation
converges arbitrarily slowly  are given in~\cite{JMGY16,GJS17}.
Lower bounds for square-root-type diffusions and for scalar SDEs
with non-Lipschitz coefficients are investigated
in~\cite{HJ19,HHM19}, while sharp lower bounds for SDEs with
discontinuous drift are obtained in~\cite{MGY23,Ell24}.
In our setting, the diffusion coefficient is uniformly positive,
and the local separation condition~\eqref{eq:intro:coeff}
at a single interface is sufficient to obtain a logarithmic
lower bound for the Euler error.

Strong convergence rates of the Euler--Maruyama scheme for
SDEs with H\"older-type diffusion coefficients are also studied
in~\cite{MN25}.
For other approximation and simulation methods for diffusions with irregular coefficients and for SDEs involving local time, we refer to \cite{LM06,EL07,LP12,EM13, EM14,AKU16,DMR16,DMR17,LLP19,BGNTW20,DC22,ALV23}.

\paragraph{Outline of the proof.}

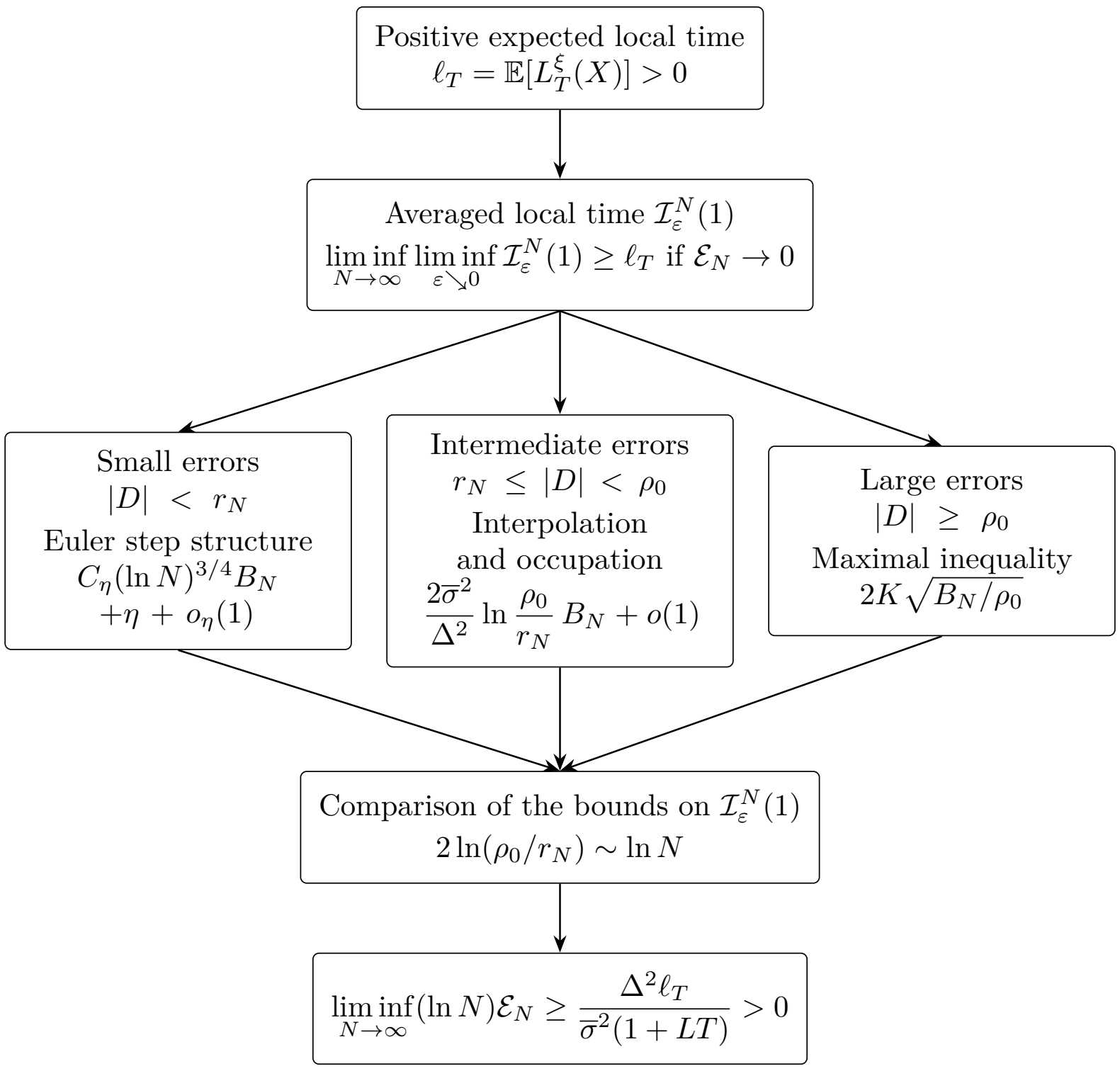
\begin{figure}[htbp]
\centering
\resizebox{!}{0.40\textheight}{
\begin{tikzpicture}[
  box/.style={draw,rounded corners=2pt,align=center,
    inner sep=6pt,font=\small},
  branch/.style={box,text width=3.6cm,minimum height=2.2cm},
  arr/.style={-{Stealth[length=2mm]},semithick},
  node distance=8mm]

\node[box] (lt) {Positive expected local time\\
  $\ell_T=\E[L_T^\xi(X)]>0$};

\node[box,below=of lt] (avg)
  {Averaged local time $\cI^N_\varepsilon(1)$\\[2pt]
  $\displaystyle
  \liminf_{N\to\infty}
  \liminf_{\varepsilon\searrow0}
  \cI^N_\varepsilon(1)\geq\ell_T$
  if $\cE_N\to0$};

\node[branch,below=12mm of avg] (mid)
  {Intermediate errors\\
  $r_N\leq |D|<\rho_0$\\[2pt]
  Interpolation and occupation\\
  $\displaystyle\frac{2\usig^2}{\Delta^2}
  \ln\frac{\rho_0}{r_N}\,B_N+o(1)$};

\node[branch,left=4mm of mid] (small)
  {Small errors\\
  $|D|<r_N$\\[2pt]
  Euler step structure\\
  $C_\eta(\ln N)^{3/4}B_N$\\
  $+\eta+o_\eta(1)$};

\node[branch,right=4mm of mid] (large)
  {Large errors\\
  $|D|\geq\rho_0$\\[2pt]
  Maximal inequality\\
  $2K\sqrt{B_N/\rho_0}$};

\node[box,below=12mm of mid] (combine)
  {Comparison of the bounds on $\cI^N_\varepsilon(1)$\\[2pt]
   $2\ln(\rho_0/r_N)\sim\ln N$};

\node[box,below=of combine] (end)
  {$\displaystyle\liminf_{N\to\infty}(\ln N)\cE_N
    \geq\frac{\Delta^2\ell_T}{\usig^2(1+LT)}>0$};

\draw[arr] (lt)--(avg);

\foreach \n in {small,mid,large}{
  \draw[arr] (avg.south)--(\n.north);
  \draw[arr] (\n.south)--(combine.north);
}

\draw[arr] (combine)--(end);

\end{tikzpicture}
}
\caption{Outline of the proof of the main theorem.
Here $D=X-Y^N$, $B_N=(1+LT)\cE_N+\kappa_N$,
$K=\usig\sqrt T+2BT$, $\rho_0=\rho/4$ and
$r_N=\sqrt{T/N}(\ln N)^{3/4}$.
The bounds on the three contributions are understood
after removing the spatial smoothing, for fixed $\eta>0$.}
\label{fig:proof-overview}
\end{figure}  
The proof of the main theorem is summarized in
Figure~\ref{fig:proof-overview}.
Let $D=X-Y^N$ and consider the interpolations
$V^\theta=(1-\theta)X+\theta Y^N$, $\theta\in[0,1]$.
For $\varepsilon>0$, let $\cI^N_\varepsilon(f)$ be defined
as in Section~\ref{sec:interpolation}. In particular,
by~\eqref{eq:interpolation:occ},
\begin{equation*}
\cI^N_\varepsilon(1)
=\int_0^1\frac{1}{2\varepsilon}
\int_{\xi-\varepsilon}^{\xi+\varepsilon}
\E[L_T^y(V^\theta)]\,\dd y\,\dd\theta.
\end{equation*}
The proof consists in obtaining upper and lower bounds
for this quantity.
By Lemma~\ref{lem:compare}, if $\cE_N\to0$, then
\begin{equation*}
\liminf_{N\to\infty}
\liminf_{\varepsilon\searrow0}
\cI^N_\varepsilon(1)\geq\ell_T>0.
\end{equation*}
To bound $\cI^N_\varepsilon(1)$ from above and thereby
obtain a lower bound for $\cE_N$, put
$\rho_0=\rho/4$ and $r_N=\sqrt{T/N}(\ln N)^{3/4}$.
For $N$ sufficiently large, by linearity of
$\cI^N_\varepsilon$, we have
\begin{equation*}
\cI^N_\varepsilon(1)
=\cI^N_\varepsilon(\1_{\{|D|<r_N\}})
+\cI^N_\varepsilon(\1_{\{r_N\leq |D|<\rho_0\}})
+\cI^N_\varepsilon(\1_{\{|D|\geq\rho_0\}}).
\end{equation*}
In the intermediate regime, the integration with respect
to $\theta$ introduces the factor $1/|D|$. Indeed,
for fixed $t$ with $D_t\neq0$, the length of the set of
$\theta\in[0,1]$ such that $|V_t^\theta-\xi|<\varepsilon$
is at most $2\varepsilon/|D_t|$
(see Item~\ref{it:interpolation:legall}
of Lemma~\ref{lem:interpolation}).
When $X_t$ and $Y^N_{\fl t}$ lie on opposite sides
of $\xi$ and are sufficiently close to it, the separation
condition~\eqref{eq:intro:coeff} gives
$\dd\langle D\rangle_t\geq\Delta^2\dd t$.
After controlling the contribution of the crossings
of $\xi$ by the Euler scheme within each time step,
we use the occupation-time formula~\eqref{eq:occ} for $D$ and are led to estimate
\begin{equation*}
\int_{r_N\leq |z|<\rho_0}
\frac{\E[L_T^z(D)]}{|z|} \, \dd z.
\end{equation*}
By Tanaka's formula (see Item~\ref{it:err:localtime}
of Lemma~\ref{lem:error}),
\begin{equation*}
\sup_{z\in\R}\E[L_T^z(D)]
\leq B_N:=(1+LT)\cE_N+\kappa_N,
\end{equation*}
where $\kappa_N=LT(\usig\sqrt{T/N}+BT/N)$.
The logarithmic factor comes from the integral
\begin{equation*}
\int_{r_N\leq |z|<\rho_0}\frac{\dd z}{|z|}
=2\ln(\rho_0/r_N)\sim\ln N.
\end{equation*}
The resulting estimate is given
in~\eqref{eq:multiscale:mid}.

The estimate in the small-error regime relies on the
fluctuations  of the exact solution within each Euler step, during which the
diffusion coefficient of the Euler scheme is frozen.
By Lemma~\ref{lem:core}, for every $\eta>0$ and $N$
sufficiently large, the corresponding contribution is
bounded, uniformly in $0<\varepsilon\leq\sqrt{T/N}$, by
\begin{equation*}
C_\eta(\ln N)^{3/4}B_N+\eta+o_\eta(1).
\end{equation*}
The contribution of the large-error regime is controlled
by Cauchy--Schwarz, using Item~\ref{it:interpolation:L2}
of Lemma~\ref{lem:interpolation} and the maximal inequality
of Item~\ref{it:err:max} of Lemma~\ref{lem:error}
(see~\eqref{eq:multiscale:large}).

Combining these estimates and letting
$\varepsilon\searrow0$, we obtain
\eqref{eq:multiscale:revised}.
Along a subsequence realizing a finite
$\liminf_{N\to\infty}(\ln N)\cE_N$, the contribution
of the large-error regime tends to zero, while that of
the small-error regime is asymptotically bounded by $\eta$.
Letting $\eta\searrow0$, we obtain
\begin{equation*}
\ell_T\leq\frac{\usig^2(1+LT)}{\Delta^2}
\liminf_{N\to\infty}(\ln N)\cE_N.
\end{equation*}
If the liminf is infinite, the inequality is immediate.

\paragraph{Organization of the paper.}
In Section~\ref{sec:setting}, we introduce the notation
and recall some preliminary estimates.
Section~\ref{sec:ito} is devoted to local-time estimates
for It\^o processes.
In Section~\ref{sec:error}, we establish estimates for
the error process and for crossings of the discontinuity.
Section~\ref{sec:interpolation} contains the estimates
for the local times of the interpolations used in the
proof of the main theorem.
In Section~\ref{sec:proofs}, we prove the main results
and study their applications to oscillating Brownian
motion and skew diffusions.

\section{Notation and preliminary estimates}\label{sec:setting}

In this section we fix our
local-time convention and record estimates for Euler increments and
continuous martingales.

\subsection{Local time and occupation-time formulas}

Throughout the paper, local times are right local times unless otherwise specified. More precisely,
let $Z=(Z_t)_{t\in[0,T]}$ be a continuous semimartingale, let $\langle Z\rangle$ denote its
quadratic variation process, and let $\operatorname{sgn}=\1_{(0,\infty)}-\1_{(-\infty,0]}$. For
$z\in\R$, the local time $L^z(Z)=(L^z_t(Z))_{t\in[0,T]}$ of $Z$ at $z$ is the continuous,
non-decreasing process determined by Tanaka's formula
\begin{equation}\label{eq:tanaka}
|Z_t-z|=|Z_0-z|+\int_0^t\operatorname{sgn}(Z_s-z)\dd Z_s+L^z_t(Z),\qquad t\in[0,T];
\end{equation}
see \cite[Chapter~VI, Theorem~1.2]{RY99}. We always work with the version of
$(z,t)\mapsto L^z_t(Z)$ that is continuous in $t$ and right-continuous with left limits in $z$;
see \cite[Chapter~VI, Theorem~1.7]{RY99}. For this version, the occupation-time formula
\begin{equation}\label{eq:occ}
\int_0^tf(Z_s)\dd\langle Z\rangle_s=\int_\R f(z)\,L^z_t(Z)\dd z
\end{equation}
holds $\P$-a.s.\ simultaneously for all $t\in[0,T]$ and all Borel measurable
$f\colon\R\to[0,\infty)$; see \cite[Chapter~VI, Corollary~1.6]{RY99}.
For the It\^o processes with uniformly positive diffusion coefficients considered below,
\eqref{eq:occ} shows that the time spent at any fixed point has Lebesgue measure zero. Since their
finite-variation parts are absolutely continuous in time, right, left and symmetric local times
coincide; see \cite[Chapter~VI, Theorem~1.7]{RY99}.

The following time-dependent occupation formula holds almost surely, simultaneously for all nonnegative Borel functions $\Psi$ on $[0,T]\times\R$
\begin{equation}\label{eq:occtime}
\int_0^T\Psi(t,Z_t)\dd\langle Z\rangle_t
=\int_\R\left(\int_0^T\Psi(t,z)\dd L_t^z(Z)\right)\dd z.
\end{equation}
Indeed, the occupation-time formula~\eqref{eq:occ}
gives~\eqref{eq:occtime} for indicators of rectangles
with rational endpoints, and the general case follows
by a monotone class argument;
see~\cite[Chapter~VI, Exercise~(1.15)]{RY99}.
In particular, $\Psi$ in~\eqref{eq:occtime} may be
random, provided that $(t,z)\mapsto\Psi(\omega,t,z)$
is non-negative and Borel measurable for $\P$-a.e.
$\omega$.

\subsection{Euler notation and elementary estimates}
\label{subsec:Euler}

For $N\in\N$, put $h=T/N$ and $t_k=kh$, $k=0,\ldots,N$.
As in the introduction, $\lfloor t\rfloor_h=h\lfloor t/h\rfloor$
denotes the last Euler grid point at or before $t$.
The Euler approximation $Y^N$ and its error $\cE_N$ are defined
in \eqref{eq:intro:em} and \eqref{eq:intro:err}.

\begin{lemma}[Euler increments]\label{lem:increments}
For every $N\in\N$ and $t\in[0,T]$,
\begin{enumerate}
\item\label{it:increments:L2} $\left(\E[|Y^N_t-Y^N_{\fl t}|^2]\right)^{1/2}\le \usig\sqrt h+Bh$;
\item\label{it:increments:tail} For every $a\ge Bh$, the Gaussian tail estimate is
\begin{equation*}
\P(|Y^N_t-Y^N_{\fl t}|\ge a)\le\exp\!\left(-\frac{(a-Bh)^2}{2\usig^2h}\right).
\end{equation*}
\end{enumerate}
\end{lemma}

\begin{proof}
If $t$ is a grid point, including $t=T$, then
$Y^N_t-Y^N_{\fl t}=0$, and both estimates follow immediately.
Otherwise let $k\in\{0,\ldots,N-1\}$ satisfy
$t_k<t<t_{k+1}$, so $t-t_k\in(0,h)$.
The Euler representation gives
\begin{equation*}
    Y^N_t-Y^N_{t_k} =\mu(Y^N_{t_k}) (t-t_k) +\sigma(Y^N_{t_k})(W_t-W_{t_k}).
\end{equation*}
Hence, almost surely, 
\begin{equation*}
\E\left[|Y^N_t-Y^N_{t_k}|^2\mid\Fb_{t_k}\right]
=\mu(Y^N_{t_k})^2 (t-t_k)^2+\sigma(Y^N_{t_k})^2 (t-t_k)
\le B^2h^2+\usig^2h.
\end{equation*}
Taking expectations and square roots proves Item~\ref{it:increments:L2}.

Let us now prove Item~\ref{it:increments:tail}. Note that
\begin{equation*}
 |Y^N_t-Y^N_{t_k}| \leq |\mu(Y^N_{t_k})| (t-t_k) + |\sigma(Y^N_{t_k})||W_t-W_{t_k}|\leq B h + \usig |W_t-W_{t_k}|.
\end{equation*}
Hence, for $a\ge Bh$, using $t-t_k\le h$
and the standard Gaussian tail bound
$2\Phib(x)\leq e^{-x^2/2}$ for $x\geq0$, we obtain
\begin{equation*}
    \P(|Y^N_t-Y^N_{t_k}|\ge a) 
    \le 2\Phib\left(\frac{a-Bh}{\usig\sqrt{t-t_k}}\right) 
    \le 2\Phib\left(\frac{a-Bh}{\usig\sqrt h}\right)
    \le \exp\left(-\frac{(a-Bh)^2}{2\usig^2h}\right).
\end{equation*}
The proof is thus complete.
\end{proof}

\subsection{Martingale estimates}\label{subsec:martingale}
In this section we recall two martingale estimates and give their proofs for the sake of completeness.
For the standard exponential-supermartingale and maximal-inequality
arguments, see also \cite[Theorem~1.3.8(i) and Problem~3.2.28]{KS91}.

\begin{lemma}[Conditional exponential maximal inequality]\label{lem:expineq}
Let $s,v>0$, let $(\mathbb G_t)_{t\in[0,s]}$ be a filtration
satisfying the usual conditions, and let $M$ be a continuous
$(\mathbb G_t)$-local martingale with $M_0=0$ and
$\langle M\rangle_s\le v$ almost surely.
For every $\mathbb G_0$-measurable random variable
$a\colon \Omega\to[0,\infty)$, almost surely,
\begin{enumerate}
\item\label{it:expineq:one} 
$
    \P\left(\sup_{r\le s} M_r\ge a\mid\mathbb G_0\right)\le e^{-a^2/(2v)};
$
\item\label{it:expineq:two} 
$
    \P\left(\sup_{r\le s}|M_r|\ge a\mid\mathbb G_0\right)\le2e^{-a^2/(2v)}.
$
\end{enumerate}
\end{lemma}

\begin{proof}
For this proof let
$\tau=\inf\{r\in[0,s]:M_r\ge a\}\wedge s$,  
with $\inf\emptyset=\infty$. Since $a$ is
$\mathbb G_0$-measurable and $M$ is continuous and adapted,
$\tau$ is a bounded stopping time. On $\left\{\sup_{r\le s}M_r\ge a\right\}$ it holds $M_\tau\ge a$.
Moreover, for each deterministic $\lambda>0$, the process
\begin{equation*}
Z^\lambda_t
=\exp\!\left(\lambda M_t-\frac{\lambda^2}{2}
                         \langle M\rangle_t\right)
\end{equation*}
is a non-negative local martingale and hence a supermartingale.
Conditional optional sampling and $\langle M\rangle_\tau\le v$
therefore give
\begin{equation*}
1\ge\E[Z^\lambda_\tau\mid\mathbb G_0]
 \ge \exp\!\left(\lambda a-\frac{\lambda^2v}{2}\right)
       \E[\1_{\left\{\sup_{r\le s}M_r\ge a\right\}} \mid\mathbb G_0].
\end{equation*}
Hence, 
\begin{equation*}
\E[\1_{\left\{\sup_{r\le s}M_r\ge a\right\}} \mid\mathbb G_0]
\le \exp\!\left(-\lambda a+\frac{\lambda^2v}{2}\right).
\end{equation*}
These inequalities hold simultaneously for all positive rational
$\lambda$ outside one null set. Taking their infimum yields the
estimate in Item~\ref{it:expineq:one}, since
\begin{equation*}
\inf_{\lambda\in\mathbb Q,\ \lambda>0}
\left(-\lambda a+\frac{\lambda^2v}{2}\right)
=-\frac{a^2}{2v}.
\end{equation*}
Applying Item~\ref{it:expineq:one} to $M$ and $-M$, and using the union bound, proves Item~\ref{it:expineq:two}.
\end{proof}

\begin{lemma}[Martingales with bounded quadratic-variation density]\label{lem:dds}
Let $u>0$, let $(\mathbb G_t)_{t\in[0,u]}$ be a filtration satisfying the usual conditions,
and let $M$ be a continuous $(\mathbb G_t)$-local martingale, starting
at zero, such that for all $0\le s\le t\le u$,
$\lsig^2(t-s)\le\langle M\rangle_t-\langle M\rangle_s
\le\usig^2(t-s)$ almost surely.
Then
\begin{enumerate}
\item\label{it:dds:1}
almost surely $\E[|M_u|\mid\mathbb G_0]\ge\lsig\sqrt{2u/\pi}$;
\item\label{it:dds:2} for $a\in\R$, $b>0$, almost surely, 
\begin{equation*}
 \min\{\P(M_u>a\mid\mathbb G_0),\P(M_u<-a\mid\mathbb G_0)\}
 \ge\Phib\!\left(\frac{a+b}{\lsig\sqrt u}\right)
 \left(1-2\Phib\!\left(\frac b{\usig\sqrt u}\right)\right);
\end{equation*}
\item\label{it:dds:3} for $a>0$,
$\P(\inf_{t\le u}M_t\le-a)\ge2\Phib(a/(\lsig\sqrt u))$.
\end{enumerate}
\end{lemma}
\begin{proof}

Set $s_1=\underline{\sigma}^2u$ and $s_2=\overline{\sigma}^2u$, and put $\mathbb G_t=\mathbb G_u$
for $t\in(u,\infty]$. By the Dambis--Dubins--Schwarz theorem
\cite[Chapter~V, Theorem~1.7]{RY99}, applied to the continuous local martingale
$(M_{t\wedge u})_{t\ge0}$, there exist, on an extension of the probability space, a filtration
$(\widetilde{\mathbb G}_v)_{v\ge0}$ and a $(\widetilde{\mathbb G}_v)$-Brownian motion $\widetilde W$
such that, almost surely, $M_t=\widetilde W_{\langle M\rangle_t}$ for all $t\in[0,u]$. Here
$\widetilde{\mathbb G}_v\supseteq\mathbb G_{\vartheta_v}$, where
$\vartheta_v=\inf\{t\ge0\colon\langle M\rangle_{t\wedge u}>v\}$, with $\inf\emptyset=\infty$, is
the time change; in particular,
$\mathbb G_0\subseteq\mathbb G_{\vartheta_0}\subseteq\widetilde{\mathbb G}_0$. Since a
$(\widetilde{\mathbb G}_v)$-Brownian motion is independent of $\widetilde{\mathbb G}_0$, the process
$\widetilde W$ is independent of $\mathbb G_0$. Moreover, $\tau=\langle M\rangle_u$ is a
$(\widetilde{\mathbb G}_v)$-stopping time, because
$\{\tau\le v\}=\{\vartheta_v\ge u\}\in\mathbb G_{\vartheta_v}$ for all $v\ge0$, and the assumption
with $s=0$ and $t=u$ gives $s_1\le\tau\le s_2$ almost surely. For any $A\in\mathbb G_0$, optional
sampling for the submartingale $|\widetilde W|$  thus
gives

\begin{equation*}
\E[\1_A|M_u|]
=\E[\1_A|\widetilde W_\tau|]
\ge\E[\1_A|\widetilde W_{s_1}|]
=\P(A)\sqrt{2s_1/\pi}.
\end{equation*}
This proves Item~\ref{it:dds:1}. For Item~\ref{it:dds:2}, note that the event
\begin{equation*}
\{\widetilde W_{s_1}>a+b\}
\cap\{\inf_{s_1\le v\le s_2}
 (\widetilde W_v-\widetilde W_{s_1})>-b\}
\end{equation*}
is contained in $\{\widetilde W_\tau>a\}$. 
The independence of Brownian increments
and the reflection principle give the stated bound, also after
intersection with an arbitrary $A\in\mathbb G_0$. The same
argument applied to $-\widetilde W$ yields the bound for the other tail. 
Finally, since $\langle M\rangle$ is continuous and
$\langle M\rangle_u\geq s_1$, the reflection principle gives
\begin{equation*}
\P\left(\inf_{0\leq t\leq u}M_t\leq-a\right)
=\P\left(\inf_{0\leq v\leq\tau}\widetilde W_v\leq-a\right)
\geq\P\left(\inf_{0\leq v\leq s_1}\widetilde W_v\leq-a\right)
=2\Phib\left(\frac{a}{\lsig\sqrt u}\right).
\end{equation*}
This proves Item~\ref{it:dds:3} and completes the proof.
\end{proof}

\section{Local-time estimates for It\^o processes}\label{sec:ito}

Throughout this section, $Z$ is a continuous adapted process on the
filtered probability space of the standing assumptions, of the form
\begin{equation}\label{eq:ito}
 Z_t=z+\int_0^t b_s\dd s+\int_0^t\zeta_s\dd W_s,
 \qquad 0\le t\le T.
\end{equation}
Here $z\in\R$ is deterministic, $b$ and $\zeta$ are progressively
measurable, and, up to $\dd t\otimes\P$-null sets,
\begin{equation}\label{eq:ito:bounds}
 |b_s|\le B,\qquad \lsig\le\zeta_s\le\usig.
\end{equation}
Note that $b$ and $\zeta$ need not be continuous in time and need not be functions of the current
state $Z_s$: the results of this section are later applied to $X$, to $Y^N$ and to the interpolations
$(1-\theta)X+\theta Y^N$, $\theta\in[0,1]$. Throughout this section,
$M_t=\int_0^t\zeta_s\dd W_s$, $t\in[0,T]$, denotes the martingale part of $Z$. By \eqref{eq:ito:bounds}, $M$ is a
continuous square-integrable martingale and, $\P$-a.s.,
\[
\underline{\sigma}^2(t-s)\le\langle M\rangle_t-\langle M\rangle_s
=\langle Z\rangle_t-\langle Z\rangle_s=\int_s^t\zeta_r^2\dd r\le\overline{\sigma}^2(t-s)
\qquad\text{for all }0\le s\le t\le T;
\]
in particular, $M$ satisfies the assumptions of Lemma~\ref{lem:dds} on $[0,u]$ for every $u\in(0,T]$.
Throughout the paper, we set $K=\overline{\sigma}\sqrt T+2BT$.

\begin{lemma}[Local-time bounds]\label{lem:ito}
For the process $Z$ in \eqref{eq:ito}, the following assertions hold for all $x,y\in\R$. 
\begin{enumerate}
\item\label{it:ito:upper} $\E[L_T^x(Z)]\le K$;
\item\label{it:ito:second} $\left(\E[|L_T^x(Z)|^2]\right)^{1/2}\le2K$;
\item\label{it:ito:occupation} For every Borel set $A\subseteq \mathbb R$,
\begin{equation*}
\E\left[\int_0^T\1_A(Z_t)\dd t\right]\le\frac K{\lsig^2}\Leb(A);
\end{equation*}
\item\label{it:ito:space} The function $x\mapsto\E[L_T^x(Z)]$ is Lipschitz continuous, with
\begin{equation*}
|\E[L_T^x(Z)]-\E[L_T^y(Z)]|\le2\left(1+\frac{BK}{\lsig^2}\right)|x-y|.
\end{equation*}
\end{enumerate}
\end{lemma}

\begin{proof}
 By \eqref{eq:ito:bounds} we have
 $\E[|M_T|]\le(\E[|M_T|^2])^{1/2}\le\usig\sqrt T$. Moreover, \eqref{eq:tanaka} and \eqref{eq:ito} show for all $x\in\R$
that $\P$-a.s.
\begin{equation}\label{eq:ito:tanaka}
L^x_T(Z)=|Z_T-x|-|z-x|-\int_0^T\sgn(Z_s-x)\,b_s\dd s-\int_0^T\sgn(Z_s-x)\,\zeta_s\dd W_s.
\end{equation}
The stochastic integral in \eqref{eq:ito:tanaka} has a bounded integrand and therefore expectation zero and second moment at
most $\usig^2T$. Moreover,  \eqref{eq:ito} implies that $\P$-a.s.\
\begin{equation}
\label{eq:bound:ZT}
|Z_T-z|\le BT+|M_T|.    
\end{equation}

{\it Proof of Item~\ref{it:ito:upper}.} The triangle inequality, \eqref{eq:ito:tanaka}, and $|b|\le B$ therefore show for all $x\in\R$
\begin{equation*}
\E\left[L^x_T(Z)\right]\le\E\left[|Z_T-z|\right]+BT\le\E\left[|M_T|\right]+2BT\le\usig\sqrt T+2BT=K.
\end{equation*}

{\it Proof of Item~\ref{it:ito:second}.} Note that \eqref{eq:ito:tanaka} and \eqref{eq:bound:ZT} also yield
\begin{equation}
    0\le L^x_T(Z)\le|M_T|+2BT+\left|\int_0^T\sgn(Z_s-x)\,\zeta_s\dd W_s\right| \quad \P\text{-a.s.},
\end{equation} 
and hence 
Minkowski's inequality implies $(\E[|L^x_T(Z)|^2])^{1/2}\le2\usig\sqrt T+2BT\le2K$.

{\it Proof of Item~\ref{it:ito:occupation}.} It holds $\P$-a.s.\ for all $t\in[0,T]$ that $\langle Z\rangle_t=\int_0^t\zeta_s^2\dd s$ with
$\zeta^2\ge\lsig^2$. Hence \eqref{eq:occ}, Tonelli's theorem, and Item~\ref{it:ito:upper} show for all $A\in\mathcal B(\R)$ that
\begin{equation*}
\E\left[\int_0^T\1_A(Z_t)\dd t\right]\le\lsig^{-2}\,\E\left[\int_0^T\1_A(Z_t)\dd\langle Z\rangle_t\right]
=\lsig^{-2}\int_A\E\left[L^x_T(Z)\right]\dd x\le K\lsig^{-2}\Leb(A).
\end{equation*}

{\it Proof of Item~\ref{it:ito:space}.} Let $x,y\in\R$. Note that for all $w\in\R$ with $\sgn(w-x)\neq\sgn(w-y)$ we have
$w\in[\min\{x,y\},\max\{x,y\}]$. Together with \eqref{eq:ito:tanaka},
\begin{equation}
    |\E[|Z_T-x|]-\E[|Z_T-y|]|+||z-x|-|z-y||\le2|x-y|,
\end{equation}
$|b|\le B$, and Item~\ref{it:ito:occupation} this gives
\begin{equation*}
\begin{split}
\left|\E[L^x_T(Z)]-\E[L^y_T(Z)]\right|&\le2|x-y|+2B\,\E\left[\int_0^T\1_{[\min\{x,y\},\max\{x,y\}]}(Z_s)\dd s\right]\\
&\le2|x-y|+2BK\lsig^{-2}|x-y|.
\end{split}
\end{equation*}
The proof is thus complete.
\end{proof}

\begin{lemma}[Lower bound for the expected local time]
\label{lem:ito:lower}
Set
\begin{equation*}
\ct=\frac{\lsig^2T}{2\lsig^2+8\pi B^2T}\leq\frac T2
\end{equation*}
and, for $r\geq0$, define
\begin{equation}\label{eq:gamma}
\gamma(r)=\max\left\{
\lsig\sqrt{\frac{2T}{\pi}}-2r-2BT,\;
2\left(\lsig\sqrt{\frac{2\ct}{\pi}}-2B\ct\right)
\Phib\left(\frac{\sqrt2(r+BT)}{\lsig\sqrt T}\right)
\right\}.
\end{equation}
Then the following assertions hold.
\begin{enumerate}
\item\label{it:ito:positive} For every $r\geq0$,
\begin{equation*}
\gamma(r)\geq
\lsig\sqrt{\frac{2\ct}{\pi}}
\Phib\left(\frac{\sqrt2(r+BT)}{\lsig\sqrt T}\right)>0.
\end{equation*}
\item\label{it:ito:gamma} For the process $Z$ in
\eqref{eq:ito} and every $x\in\R$,
\begin{equation*}
\E[L_T^x(Z)]\geq\gamma(|z-x|).
\end{equation*}
\end{enumerate}
\end{lemma}

\begin{proof}
Since $\ct(2\lsig^2+8\pi B^2T)=\lsig^2T$, we have
$8\pi B^2\ct\leq\lsig^2$.
Hence,
\begin{equation}
\label{eq:sigma_bound}
2B\ct\le\frac12\lsig\sqrt{\frac{2\ct}{\pi}}
\qquad\text{and therefore}\qquad
\lsig\sqrt{\frac{2\ct}{\pi}}-2B\ct\ge\frac12\lsig\sqrt{\frac{2\ct}{\pi}}>0,
\end{equation}
which together with \eqref{eq:gamma} establishes Item~\ref{it:ito:positive}.

Next let $x\in\R$.
By \eqref{eq:ito:tanaka}, the triangle inequality, $|Z_T-z|\ge|M_T|-BT$, and
Item~\ref{it:dds:1} of Lemma~\ref{lem:dds} (applied to $M$ with $u\curvearrowleft T$) we have
\begin{equation}\label{eq:ito:first}
\begin{split}
\E[L^x_T(Z)]&\ge\E[|Z_T-x|]-|z-x|-BT\ge\E[|Z_T-z|]-2|z-x|-BT\\
&\ge\E[|M_T|]-2|z-x|-2BT\ge\lsig\sqrt{\tfrac{2T}\pi}-2|z-x|-2BT.
\end{split}
\end{equation}
For the second lower bound, let $\tau=\inf(\{t\in[0,T/2]\colon Z_t=x\}\cup\{T/2\})$ and
$E=\{Z_\tau=x\}$. Since $Z$ is continuous and adapted, $\tau$ is a stopping time; moreover, $Z$ is
progressively measurable, so that $Z_\tau$ is $\Fb_\tau$-measurable (see, e.g.,
\cite[Proposition~1.2.18]{KS91}). Hence $E\in\Fb_\tau$. Since the set
$\{t\in[0,T/2]\colon Z_t=x\}$ is closed, the infimum is attained whenever this set is non-empty,
so that $E=\{\exists\,t\in[0,T/2]\colon Z_t=x\}$. Moreover, $\tau+\mathfrak t\le T$ since
$\mathfrak t\le T/2$. We claim that
\begin{equation}\label{eq:ito:hit}
\P(E)\ge2\,\Phib\left(\frac{\sqrt2\,(|z-x|+BT)}{\lsig\sqrt T}\right).
\end{equation}
If $z=x$, then $E=\Omega$ and \eqref{eq:ito:hit} is obvious. If $z>x$, then by \eqref{eq:ito} and $|b|\leq B$,
we have $\P$-a.s., for every $t\in[0,T/2]$,
\begin{equation*}
Z_t-x=z-x+\int_0^t b_s\dd s+M_t
\leq z-x+BT+M_t.
\end{equation*}
Hence, by continuity of $Z$, 
\begin{equation*}
\left\{\inf\nolimits_{t\in[0,T/2]}M_t\le-(z-x+BT)\right\}\subseteq\left\{\inf\nolimits_{t\in[0,T/2]}(Z_t-x)\le0\right\}\subseteq E.
\end{equation*}
Item~\ref{it:dds:3} of Lemma~\ref{lem:dds}
(applied with $u\curvearrowleft T/2$,
$a\curvearrowleft z-x+BT$) establishes \eqref{eq:ito:hit}. If
$z<x$, the same argument applied to $-M$ establishes \eqref{eq:ito:hit}.

Next, let $\mathbb G_r=\Fb_{\tau+r}$ and $\mathcal N_r=M_{\tau+r}-M_\tau$ for
$r\in[0,\mathfrak t]$. The filtration $(\mathbb G_r)_{r\in[0,\mathfrak t]}$ satisfies the usual
conditions. Since $\tau+r$, $r\in[0,\mathfrak t]$, are stopping times bounded by $T$, the optional
sampling theorem (see, e.g., \cite[Theorem~1.3.22]{KS91}), applied to the martingales $M$ and
$M^2-\langle M\rangle$, shows that $\mathcal N$ is a continuous $(\mathbb G_r)$-martingale with
$\mathcal N_0=0$ and, $\P$-a.s.,
\[
\langle\mathcal N\rangle_r=\langle M\rangle_{\tau+r}-\langle M\rangle_\tau
=\int_\tau^{\tau+r}\zeta_s^2\dd s, \qquad r\in[0,\mathfrak t].
\]
In particular, $\mathcal N$
satisfies the assumptions of Lemma~\ref{lem:dds} with $u\curvearrowleft\mathfrak t$, and Item~\ref{it:dds:1} of that
lemma gives, $\P$-a.s.,
\[
\E[|\mathcal N_{\mathfrak t}|\mid\Fb_\tau]\ge\underline{\sigma}\sqrt{2\mathfrak t/\pi}.
\]
Moreover, on $E$ we have $Z_\tau=x$ and therefore
\[|Z_{\tau+\mathfrak t}-x|-|Z_\tau-x|=|Z_{\tau+\mathfrak t}-Z_\tau|\ge|\mathcal N_{\mathfrak t}|-B\mathfrak t.
\]
Together with \eqref{eq:tanaka}, \eqref{eq:ito},  $|b|\le B$ and the monotonicity of $L^x(Z)$, this gives $\P$-a.s.
\[
\1_E\,L^x_T(Z)\ge\1_E\bigl(L^x_{\tau+\mathfrak t}(Z)-L^x_\tau(Z)\bigr)
\ge\1_E\biggl(|\mathcal N_{\mathfrak t}|-2B\mathfrak t-\int_\tau^{\tau+\mathfrak t}\operatorname{sgn}(Z_s-x)\,\zeta_s\dd W_s\biggr).
\]
Since $E\in\Fb_\tau$, by the optional sampling theorem,
\begin{equation*}
\E\left[\1_E\int_\tau^{\tau+\ct}
\sgn(Z_s-x)\zeta_s\dd W_s\right]=0.
\end{equation*}
Hence, by \eqref{eq:sigma_bound} and \eqref{eq:ito:hit},
\begin{equation*}
\begin{split}
\E[L^x_T(Z)]&\ge\E\left[\1_E\left(\E[|\mathcal N_{\ct}|\,|\,\Fb_\tau]-2B\ct\right)\right]\ge\left(\lsig\sqrt{\tfrac{2\ct}\pi}-2B\ct\right)\P(E)\\
&\ge2\left(\lsig\sqrt{\tfrac{2\ct}\pi}-2B\ct\right)\Phib\left(\frac{\sqrt2\,(|z-x|+BT)}{\lsig\sqrt T}\right).
\end{split}
\end{equation*}
Combining this with \eqref{eq:gamma} and \eqref{eq:ito:first} establishes Item~\ref{it:ito:gamma}.
\end{proof}

\begin{lemma}\label{lem:grid}
Let $Z$ satisfy \eqref{eq:ito}, let $N,m\in\N$, $h=T/N$, and let $I\subseteq\R$ be a union of $m$ intervals. Then
\begin{equation*}
h\sum_{k=0}^{N-1}\P\left(Z_{kh}\in I\right)\le\frac{4K}{3\lsig^2}\left(\Leb(I)+2m\left(2\usig\sqrt h+Bh\right)\right).
\end{equation*}
\end{lemma}

\begin{proof}
Let $\delta=2\usig\sqrt h+Bh$ and
$I^\delta=\{w\in\R\colon(\exists\,v\in I\colon|w-v|\le\delta)\}$.
Writing $I$ as a union of at most $m$ disjoint interval components,
each enlargement adds at most $2\delta$ to its length. Thus
$\Leb(I^\delta)\le\Leb(I)+2m\delta$.
Now let $k\in\{0,1,\dots,N-1\}$ and $t\in[kh,(k+1)h]$. By \eqref{eq:ito} and $|b|\le B$ we have $|Z_t-Z_{kh}|\le Bh+|M_t-M_{kh}|$ $\P$-a.s., and since
$\P$-a.s.
\begin{equation*}
\E\left[|M_t-M_{kh}|^2\,\middle|\,\Fb_{kh}\right]=\E\left[\int_{kh}^t\zeta_s^2\dd s\,\middle|\,\Fb_{kh}\right]\le\usig^2h,
\end{equation*}
the (conditional) Chebyshev inequality gives $\P(|M_t-M_{kh}|>2\usig\sqrt h\,|\,\Fb_{kh})\le 1/4$ $\P$-a.s. Hence
\begin{equation*}
\begin{split}
\P\left(Z_t\in I^\delta\right)&\ge\P\left(\{Z_{kh}\in I\}\cap\{|M_t-M_{kh}|\le2\usig\sqrt h\}\right)\\
&=\E\left[\1_{\{Z_{kh}\in I\}}\,\P(|M_t-M_{kh}|\le2\usig\sqrt h\,|\,\Fb_{kh})\right]\ge\tfrac34\,\P(Z_{kh}\in I).
\end{split}
\end{equation*}
Integrating over $t\in[kh,(k+1)h]$, summing over $k\in\{0,1,\dots,N-1\}$, and using Item~\ref{it:ito:occupation} of Lemma~\ref{lem:ito} we arrive at
\begin{equation*}
h\sum_{k=0}^{N-1}\P(Z_{kh}\in I)\le\frac43\int_0^T\P(Z_t\in I^\delta)\dd t\le\frac{4K}{3\lsig^2}\Leb(I^\delta)
\le\frac{4K}{3\lsig^2}\left(\Leb(I)+2m\delta\right). \qedhere
\end{equation*}
\end{proof}

\begin{lemma}[One-step local-time increments]\label{lem:steplt}
Let $N\in\N$, $k\in\{0,\dots,N-1\}$, $y \in \R$, let $h=T/N$ and $t_k=kh$ be as in Section~\ref{subsec:Euler}, and assume that
$B\sqrt h\le\overline{\sigma}/3$.  Then, for the process $Z$
in \eqref{eq:ito}, the following bounds hold $\P$-a.s.:
\begin{enumerate}
\item\label{it:steplt:second}  $\displaystyle\Bigl(\E\Bigl[\bigl|L^y_{t_{k+1}}(Z)-L^y_{t_k}(Z)\bigr|^2\Bigm|\Fb_{t_k}\Bigr]\Bigr)^{1/2}
\le3\overline{\sigma}\sqrt h$;
\item\label{it:steplt:conditional} $\displaystyle\E\Bigl[L^y_{t_{k+1}}(Z)-L^y_{t_k}(Z)\Bigm|\Fb_{t_k}\Bigr]
\le3 \overline{\sigma}\sqrt {2h}\,\exp\biggl(-\frac{[(|Z_{t_k}-y|-Bh)^+]^2}{4\overline{\sigma}^2h}\biggr)$.
\end{enumerate}
\end{lemma}

\begin{proof}
Let 
$E=\{\exists s\in[t_k,t_{k+1}] \colon Z_s=y\}$.
Tanaka's formula and $|b|\le B$ yield
\begin{equation*}
\begin{split}
0& \le L^y_{t_{k+1}}(Z)-L^y_{t_k}(Z) \\
&=|Z_{t_{k+1}}-y|-|Z_{t_k}-y|
 -\int_{t_k}^{t_{k+1}}\sgn(Z_s-y)b_s\dd s
-\int_{t_k}^{t_{k+1}}\sgn(Z_s-y)\zeta_s\dd W_s\\
&\le |M_{t_{k+1}}-M_{t_k}|+2Bh
 +\left|\int_{t_k}^{t_{k+1}}\sgn(Z_s-y)\zeta_s\dd W_s\right|.
\end{split}
\end{equation*}
The (conditional) It\^o isometry, Minkowski's inequality and
$B\sqrt h\le\usig/3$ show that
\begin{equation}\label{eq:steplt:L2}
\left(\E\left[|L^y_{t_{k+1}}(Z)-L^y_{t_k}(Z)|^2\mid\Fb_{t_k}\right]\right)^{1/2}
\le2\usig\sqrt h+2Bh\le3\usig\sqrt h.
\end{equation}
This proves Item~\ref{it:steplt:second}.

The local-time increment vanishes on $E^c$, since $\dd L^y(Z)$
is supported on $\{s \colon Z_s=y\}$; see
\cite[Chapter~VI, Proposition~1.3]{RY99}.
On $E$, there exists $s\in[t_k,t_{k+1}]$ with $Z_s=y$.
By \eqref{eq:ito}, almost surely on $E$,
\begin{equation*}
\begin{split}
|Z_{t_k}-y|=|Z_s-Z_{t_k}|
&\le \left|\int_{t_k}^s b_u\dd u\right|+|M_s-M_{t_k}|
\le Bh+\sup_{u\in[t_k,t_{k+1}]}|M_u-M_{t_k}|.
\end{split}
\end{equation*}
Consequently, up to a null set,
\begin{equation*}
E\subseteq\left\{\sup_{s\in[t_k,t_{k+1}]}
|M_s-M_{t_k}|\ge (|Z_{t_k}-y|-Bh)^+\right\}.
\end{equation*}
Apply Item~\ref{it:expineq:two} of Lemma~\ref{lem:expineq} to $(M_{t_k+r}-M_{t_k})_{r\in[0,h]}$
with $\mathbb G_r\curvearrowleft\Fb_{t_k+r}$, 
$v\curvearrowleft\usig^2h$ and
$a\curvearrowleft(|Z_{t_k}-y|-Bh)^+$. This gives
\begin{equation}\label{eq:steplt:reach}
\P(E\mid\Fb_{t_k})\le2\exp\!\left(
-\frac{[(|Z_{t_k}-y|-Bh)^+]^2}{2\usig^2h}\right).
\end{equation}
Since the local-time increment vanishes on $E^c$, the conditional Cauchy--Schwarz inequality, \eqref{eq:steplt:L2} and
\eqref{eq:steplt:reach} give
\begin{align*}
\E\Bigl[L^y_{t_{k+1}}(Z)-L^y_{t_k}(Z)\Bigm|\Fb_{t_k}\Bigr]
&=\E\Bigl[\1_E\bigl(L^y_{t_{k+1}}(Z)-L^y_{t_k}(Z)\bigr)\Bigm|\Fb_{t_k}\Bigr]\\
&\le\P(E\mid\Fb_{t_k})^{1/2}
\Bigl(\E\Bigl[\bigl|L^y_{t_{k+1}}(Z)-L^y_{t_k}(Z)\bigr|^2\Bigm|\Fb_{t_k}\Bigr]\Bigr)^{1/2},
\end{align*}
which proves Item~\ref{it:steplt:conditional}.
\end{proof}

\section{The error and crossings of the discontinuity}\label{sec:error}
In this section, we establish some estimates for the error
process $D=X-Y^N$ and for crossings of the discontinuity
at the threshold $\xi$. 
To do so, we compare the positions of the solution and the Euler approximation
relative to $\xi$. Let $H=\1_{[\xi,\infty)}$ and define
$\Sfr,\Sct,\Sinc\subseteq[0,T]\times\Omega$ by
\begin{align*}
 &\Sfr=\{(t,\omega):H(X_t(\omega))\ne H(Y^N_{\fl t}(\omega))\},\\
 &\Sct=\{(t,\omega):H(X_t(\omega))\ne H(Y^N_t(\omega))\},\\
 &\Sinc=\{(t,\omega):H(Y^N_t(\omega))\ne H(Y^N_{\fl t}(\omega))\}.
\end{align*}
Thus $\Sfr$ records when $X_t$ and the frozen Euler value $Y^N_{\fl t}$ lie on
opposite sides of $\xi$. The set $\Sct$ compares $X_t$ and $Y^N_t$,
while $\Sinc$ records when $Y^N_t$ and $Y^N_{\fl t}$
lie on opposite sides of $\xi$. 
Since $H$ takes values in $\{0,1\}$,
\begin{equation}\label{eq:S1S}
\1_{\Sct}=\left|\1_{\Sfr}-\1_{\Sinc}\right|\le\1_{\Sfr}+\1_{\Sinc}.
\end{equation}
The process $D$ and the sets $\Sfr$, $\Sct$ and $\Sinc$ depend on $N$, as do the
quantities derived from them below. As with $h$ and $t_k$, we do not indicate this
dependence in the notation.
Moreover, recall that $\kappa_N=LT(\usig\sqrt h+Bh)$.

\begin{lemma}[Error estimates]\label{lem:error}
For every $N\ge1$, the following assertions hold.
\begin{enumerate}
\item\label{it:err:positive} The Euler error satisfies $0<\cE_N<\infty$.
\item\label{it:err:drift} The integrated drift error satisfies
\begin{equation*}
\E\left[\int_0^T|\mu(X_s)-\mu(Y^N_{\fl s})|\dd s\right]\le LT\cE_N+\kappa_N.
\end{equation*}
\item\label{it:err:localtime}
For every $z\in\R$, 
$
    \E[L_T^z(D)]\leq(1+LT)\cE_N+\kappa_N
$.
\item\label{it:err:max} For every $\lambda>0$, the maximal error satisfies 
\begin{equation*}
\P\left(\sup_{t\le T}|X_t-Y^N_t|\ge\lambda\right)\le\frac{(1+LT)\cE_N+\kappa_N}{\lambda}.
\end{equation*}
\item\label{it:err:sep}For every $(t,\omega)\in\Sfr$ such that both $|X_t-Y^N_t|$ and $|Y^N_t-Y^N_{\fl t}|$ are less than $\rho/4$,
\begin{equation*}
\left(\sigma(X_t)-\sigma(Y^N_{\fl t})\right)^2\ge\Delta^2.
\end{equation*}
\end{enumerate}
\end{lemma}

\begin{proof}
Throughout this proof, let $D=X-Y^N$. Note that, by \eqref{eq:intro:sde} and
\eqref{eq:intro:em}, we have $D=A+M$, where
\begin{equation*}
A_t =\int_0^t \left(\mu(X_s)-\mu(Y^N_{\fl s})\right) \! \dd s \qquad \text{and} \qquad
 M_t=\int_0^t \left(\sigma(X_s)-\sigma(Y^N_{\fl s})\right) \!\dd W_s. 
\end{equation*}
Let us also define
\begin{equation*}
\Theta=\int_0^T|\mu(X_s)-\mu(Y^N_{\fl s})| \dd s.
\end{equation*}
Since $|\sigma(x)-\sigma(y)|\leq\usig$, $M$ is a
square-integrable martingale. As $A$ has finite variation,
\begin{equation}\label{eq:err:qv}
\langle D\rangle_t=\langle M\rangle_t
=\int_0^t\left(\sigma(X_s)-\sigma(Y^N_{\fl s})\right)^2
\dd s.
\end{equation}

{\it Proof of Item~\ref{it:err:positive}}. Note that
$|A_t|\leq 2BT$ and $\E[|M_t|]\leq\usig\sqrt T$
for every $t\in[0,T]$. Consequently,
$\cE_N\leq 2BT+\usig\sqrt T<\infty$.

Next, suppose that $\cE_N=0$. Then $\E[|D_t|]=0$ for every
$t\in[0,T]$. Taking a countable dense set of times and using
continuity shows that,  almost surely, $D_t=0$ for all $t\in[0,T]$.
Therefore, $\langle D\rangle_T=0$, and
\eqref{eq:err:qv}, restricted to the first Euler step,
yields 
\begin{equation*}
\int_0^h|\sigma(Y^N_s)-\sigma(x_0)|^2\dd s=0
\qquad\text{$\P$-a.s.}
\end{equation*}
Taking expectations and applying Tonelli's theorem, we obtain
$\E[|\sigma(Y^N_s)-\sigma(x_0)|^2]=0$ for almost every $s\in(0,h)$.
Fix one such $s$. On the first step,
$Y^N_s=x_0+\mu(x_0)s+\sigma(x_0)W_s$, whose Gaussian density
is strictly positive on $\R$, because $\sigma(x_0)>0$.
It follows that $\sigma(x)=\sigma(x_0)$ for almost
every $x\in\R$. In particular, we can choose
$u\in(\xi-\rho,\xi)$ and $v\in(\xi,\xi+\rho)$ with
$\sigma(u)=\sigma(v)=\sigma(x_0)$, contradicting
\eqref{eq:intro:coeff}. Thus $\cE_N>0$.

{\it Proof of Item~\ref{it:err:drift}.}
By the
Lipschitz continuity of $\mu$,
$
|\mu(X_s)-\mu(Y^N_{\fl s})|
\leq L|D_s|+L|Y^N_s-Y^N_{\fl s}|.
$
Hence, by Tonelli's theorem and
Item~\ref{it:increments:L2} of Lemma~\ref{lem:increments},
\begin{equation*}
    \E[\Theta]\leq LT\cE_N+LT(\usig\sqrt h+Bh)
=LT\cE_N+\kappa_N.
\end{equation*}

{\it Proof of Item~\ref{it:err:localtime}.}
Let $z\in\R$. By \eqref{eq:tanaka} and $D_0=0$,
it holds $\P$-a.s.~that
\begin{equation*}
L^z_T(D)=|D_T-z|-|z|
-\int_0^T\sgn(D_s-z)\dd A_s
-\int_0^T\sgn(D_s-z)\dd M_s.
\end{equation*}
Since $M$ is a square-integrable martingale,
$|\int_0^T\sgn(D_s-z)\dd A_s|\leq\Theta$ and
$|D_T-z|-|z|\leq|D_T|$, Item~\ref{it:err:drift} gives
\begin{equation*}
\E[L^z_T(D)]\leq\E[|D_T|]+\E[\Theta]
\leq(1+LT)\cE_N+\kappa_N.
\end{equation*}

{\it Proof of Item~\ref{it:err:max}.}
Let $\lambda>0$ and let
$Q_t:=|D_t|+\int_0^t|\mu(X_s)-\mu(Y^N_{\fl s})|\dd s$
for $t\in[0,T]$. By \eqref{eq:tanaka} and $D_0=0$,
it holds $\P$-a.s.\ for all $t\in[0,T]$ that
\begin{equation*}
Q_t=\int_0^t\left(\sgn(D_s)\left(\mu(X_s)-\mu(Y^N_{\fl s})\right)+\left|\mu(X_s)-\mu(Y^N_{\fl s})\right|\right)\dd s+L^0_t(D)+\int_0^t\sgn(D_s)\dd M_s.
\end{equation*}
The first two terms on the right-hand side are
non-decreasing and the last one is a square-integrable
martingale. Thus $Q$ is a non-negative continuous
submartingale.
Doob's maximal inequality (cf., e.g., \cite[Theorem~1.3.8]{KS91}), $|D|\le Q$, and Item~\ref{it:err:drift} therefore give
\begin{align*}
    & \P\left(\sup\nolimits_{t\in[0,T]}|D_t|\ge\lambda\right)\le\P\left(\sup\nolimits_{t\in[0,T]}Q_t\ge\lambda\right)\\
    & \qquad \le\frac{\E[Q_T]}\lambda
=\frac{\E[|D_T|]+\E[\Theta]}\lambda\le\frac{(1+LT)\cE_N+\kappa_N}\lambda.
\end{align*}

{\it Proof of Item~\ref{it:err:sep}.}
Let $(t,\omega)\in\Sfr$ with $|D_t(\omega)|<\rho/4$ and $|Y^N_t(\omega)-Y^N_{\fl t}(\omega)|<\rho/4$, and let $a=X_t(\omega)$, $b=Y^N_{\fl t}(\omega)$. 
The triangle inequality gives
$|a-b|\le|D_t(\omega)|+|Y^N_t(\omega)-Y^N_{\fl t}(\omega)|<\frac\rho2$, and $(t,\omega)\in \Sfr$ means $H(a)\neq H(b)$. 
Since $H(a)\neq H(b)$ and $|a-b|<\rho/2$, one of
$a,b$ belongs to $[\xi,\xi+\rho/2)$ and the other to
$(\xi-\rho/2,\xi)$. The conclusion follows from~\eqref{eq:intro:coeff}.

\end{proof}

Recall that $K=\usig\sqrt T+2BT$.

\begin{lemma}[Euler crossing estimate]\label{lem:S2}
For all $N\ge3$,
\begin{equation*}
\E\left[\int_0^T\1_{\Sinc}(t)\dd t\right]
\le\left[\frac{4K}{3\lsig^2}
\left((2\sqrt2+4)\usig\sqrt T+4BT\right)+T\right]
\sqrt{\frac{\ln N}{N}}.
\end{equation*}
\end{lemma}

\begin{proof}
Let $a=\usig\sqrt{2h\ln(N)}+Bh$, $k\in\{0,1,\dots,N-1\}$, and $t\in[t_k,t_{k+1})$. For all $\omega\in\Omega$ with
$(t,\omega)\in \Sinc$ the point $\xi$ lies between $Y^N_{t_k}(\omega)$ and $Y^N_t(\omega)$, so that
$|Y^N_{t_k}(\omega)-\xi|\le|Y^N_t(\omega)-Y^N_{t_k}(\omega)|$. 
Hence,
\begin{align*}
\P\left((t,\cdot)\in\Sinc\right)
&\leq\P\left(|Y^N_{t_k}-\xi|\leq a\right)
+\P\left(|Y^N_t-Y^N_{t_k}|>a\right)\\
&\leq\P\left(|Y^N_{t_k}-\xi|\leq a\right)+\frac1N,
\end{align*}
where the last inequality follows from
Item~\ref{it:increments:tail} of
Lemma~\ref{lem:increments} and the choice of $a$. 
By the integral Euler representation~\eqref{eq:intro:em},
$Y^N$ satisfies the assumptions of~\eqref{eq:ito}.
Hence, Tonelli's theorem and Lemma~\ref{lem:grid}
(applied to $Y^N$ with $m\curvearrowleft1$ and
$I\curvearrowleft[\xi-a,\xi+a]$) yield 
\begin{equation*}
\E\left[\int_0^T\1_{\Sinc}(t)\dd t\right]
\leq h\sum_{k=0}^{N-1}\P(|Y^N_{t_k}-\xi|\leq a)+\frac TN
\leq\frac{4K}{3\lsig^2}(2a+4\usig\sqrt h+2Bh)+\frac TN.
\end{equation*}
Observing that $\ln N \ge1$, $h=T/N$, and $1/N\le 1/{\sqrt N}\le\sqrt{\ln N/N}$ completes the proof.
\end{proof}

\begin{lemma}\label{lem:noisefloor}
Let $N \in \N$ be such that $B\sqrt h\le1$ and let
$K_1\in[1+\usig\sqrt{2\ln(2)},\infty)$.
Set
\begin{equation*}
p:=\Phib\left(\frac{\sqrt2\,(K_1+2)}{\lsig}\right)\left(1-2\,\Phib\left(\frac1\usig\right)\right).
\end{equation*}
For $k\in\{0,1,\dots,N-1\}$, define
\begin{equation*}
\Omega^{(1)}_k:=\left\{|X_{t_k}-\xi|\le K_1\sqrt h\right\}\cup\left\{|X_{t_k}-\xi|>K_1\sqrt h,\ H(X_{t_k})\neq H(Y^N_{t_k})\right\}\in\Fb_{t_k}.
\end{equation*}
Then $p\in (0,1/2]$ and for every $G\in\Fb_{t_k}$,
\begin{equation*}
\E\left[\1_{G\cap\Omega^{(1)}_k}\int_{t_k}^{t_{k+1}}\1_{\Sfr}(t)\dd t\right]\ge\frac{p\,h}2\,\P(G\cap\Omega^{(1)}_k).
\end{equation*}
\end{lemma}

\begin{proof}[Proof of Lemma~\ref{lem:noisefloor}]
Since $\Phib(x)\in(0,1/2)$ for every $x>0$,
we have $p\in(0,1/2]$.
Let $z=X_{t_k}$, $x=Y^N_{t_k}$ and $G\in\Fb_{t_k}$.
Set $\mathbb G_r=\Fb_{t_k+r}$ for $r\in[0,h]$ and let
$\mathcal N$ be the continuous version of the
$\mathbb G$-martingale defined by
$\mathcal N_r=\int_{t_k}^{t_k+r}\sigma(X_s)\dd W_s$,
$r\in[0,h]$.
Then $\P$-a.s., for all $0\leq r_1\leq r_2\leq h$,
\begin{equation*}
\lsig^2(r_2-r_1)\le\langle\mathcal N\rangle_{r_2}-\langle\mathcal N\rangle_{r_1}\le\usig^2(r_2-r_1).
\end{equation*}
By \eqref{eq:intro:sde}, $|\mu|\leq B$ and
$B\sqrt h\leq1$, we have $\P$-a.s.,
for all $u\in[0,h]$,
\begin{equation}\label{eq:nf:drift}
\left|X_{t_k+u}-z-\mathcal N_u\right|\le Bh\le\sqrt h.
\end{equation}
Since $\fl t=t_k$ for $t\in[t_k,t_{k+1})$, we have $\{\omega\in\Omega\colon(t,\omega)\in \Sfr\}=\{H(X_t)\neq H(x)\}$ for these
$t$, and Tonelli's theorem shows
\begin{equation}\label{eq:nf:tonelli}
\E\left[\1_G\int_{t_k}^{t_{k+1}}\1_{\Sfr}(t)\dd t\right]=\int_0^h\P\left(G\cap\{H(X_{t_k+u})\neq H(x)\}\right)\dd u.
\end{equation}
Consider first the case $G\subseteq\{|z-\xi|\le K_1\sqrt h\}$ and $u\in[\frac h2,h]$. By \eqref{eq:nf:drift}, $\P$-a.s.
\begin{equation*}
G\cap\{\mathcal N_u>(K_1+1)\sqrt h\}\subseteq G\cap\{X_{t_k+u}>\xi\}\quad\text{and}\quad
G\cap\{\mathcal N_u<-(K_1+1)\sqrt h\}\subseteq G\cap\{X_{t_k+u}<\xi\}.
\end{equation*}
By Item~\ref{it:dds:2} of Lemma~\ref{lem:dds}
(applied to $\mathcal N$ on $[0,u]$ with
$a\curvearrowleft(K_1+1)\sqrt h$ and
$b\curvearrowleft\sqrt h$), we have $\P$-a.s.
\begin{align*}
&\min\left\{
\P(\mathcal N_u>(K_1+1)\sqrt h\mid\Fb_{t_k}),
\P(\mathcal N_u<-(K_1+1)\sqrt h\mid\Fb_{t_k})
\right\}\\
&\qquad\geq
\Phib\left(\frac{(K_1+2)\sqrt h}{\lsig\sqrt u}\right)
\left(1-2\Phib\left(\frac{\sqrt h}{\usig\sqrt u}\right)\right)
\geq p,
\end{align*}
where the last inequality follows from $h/2\leq u\leq h$.
Since $G\cap\{H(x)=0\}$ and $G\cap\{H(x)=1\}$
belong to $\Fb_{t_k}$, the preceding inclusions yield
$\P(G\cap\{H(X_{t_k+u})\neq H(x)\})\geq p\,\P(G)$.
With \eqref{eq:nf:tonelli} this shows
$\E[\1_G\int_{t_k}^{t_{k+1}}\1_{\Sfr}(t)\dd t]
\geq\frac{ph}2\,\P(G)$ in this case.

Consider next the case $G\subseteq\{|z-\xi|>K_1\sqrt h,\,H(z)\neq H(x)\}$ and $u\in(0,h]$. By \eqref{eq:nf:drift}, $\P$-a.s.
\begin{equation*}
G\cap\{z\ge\xi\}\cap\{H(X_{t_k+u})=H(x)\}\subseteq\left\{\sup\nolimits_{r\in[0,u]}(-\mathcal N_r)\ge(K_1-1)\sqrt h\right\}
\end{equation*}
and
\begin{equation*}
G\cap\{z<\xi\}\cap\{H(X_{t_k+u})=H(x)\}\subseteq\left\{\sup\nolimits_{r\in[0,u]}\mathcal N_r\ge(K_1-1)\sqrt h\right\}.
\end{equation*}
Item~\ref{it:expineq:one} of Lemma~\ref{lem:expineq} (applied to $\mathcal N$ and to $-\mathcal N$ with $s\curvearrowleft u$, $v\curvearrowleft\usig^2h$,
$a\curvearrowleft(K_1-1)\sqrt h$) and $(K_1-1)^2\ge2\usig^2\ln(2)$ hence imply
\begin{equation*}
\P\left(G\cap\{H(X_{t_k+u})=H(x)\}\right)\le\exp\left(-\frac{(K_1-1)^2}{2\usig^2}\right)\P(G)\le\tfrac12\,\P(G),
\end{equation*}
and \eqref{eq:nf:tonelli} and the bound $p\le1/2$ show $\E[\1_G\int_{t_k}^{t_{k+1}}\1_{\Sfr}(t)\dd t]\ge\frac h2\,\P(G)\ge\frac{ph}2\,\P(G)$
in this case.

Finally, for every $G\in\Fb_{t_k}$ the set $G\cap\Omega^{(1)}_k$ is the disjoint union of the sets
$G\cap\{|z-\xi|\le K_1\sqrt h\}\in\Fb_{t_k}$ and $G\cap\{|z-\xi|>K_1\sqrt h,\,H(z)\neq H(x)\}\in\Fb_{t_k}$, so the two cases
establish Lemma~\ref{lem:noisefloor}.
\end{proof}

\section{Local times of the interpolations}\label{sec:interpolation}

For this section and the proof of the main theorem, let
$V^\theta=(1-\theta)X+\theta Y^N$ for $\theta\in[0,1]$.
Such interpolations have been used to study SDEs with
irregular diffusion coefficients; see, e.g.,~\cite{LeG84}.
Like the error process $D$, the interpolations $V^\theta$ depend on $N$, and so do the
processes $q^\theta$ and $\varphi^\varepsilon$ and the functional $\cI^N_\varepsilon$
defined below. Of these, only $\cI^N_\varepsilon$ carries the index $N$ in the notation,
since the proof of the main theorem bounds $\cI^N_\varepsilon(1)$ from above and from
below for large $N$.

For $\theta\in[0,1]$, define the squared diffusion coefficient
$q^\theta$ by
\begin{equation*}
q^\theta_t=\left((1-\theta)\sigma(X_t)
+\theta\sigma(Y^N_{\fl t})\right)^2,\qquad t\in[0,T].
\end{equation*}
Note that $V^\theta$ is an It\^o process with drift
$(1-\theta)\mu(X_t)+\theta\mu(Y^N_{\fl t})$ and
squared diffusion coefficient $q^\theta_t$.
Since $\sigma$ takes values in $[\lsig,\usig]$,
we have $\lsig^2\leq q^\theta_t\leq\usig^2$.
Here the positivity of $\sigma$ is essential:
uniform ellipticity of $\sigma^2$ alone does not ensure
uniform ellipticity of the interpolations.

For $\varepsilon>0$, define $\varphi^\varepsilon$ by
\begin{equation*}
\varphi^\varepsilon_t
=\int_0^1
\frac{\1_{(\xi-\varepsilon,\xi+\varepsilon)}(V^\theta_t)}
{2\varepsilon}\,q^\theta_t\dd\theta,
\qquad t\in[0,T].
\end{equation*}
For any non-negative progressively measurable process $f$, set
\begin{equation*}
\cI^N_\varepsilon(f):=\E\left[
\int_0^T f_t\,\varphi^\varepsilon_t\dd t\right].
\end{equation*}
The quantity $\cI^N_\varepsilon(f)$ is obtained by averaging
the local times of the interpolations with respect to
$\theta$, smoothing in space around $\xi$, and weighting
in time by $f$.
The integrand defining $\cI^N_\varepsilon(f)$ is jointly
measurable in $(\theta,t,\omega)$.
By Tonelli's theorem and the occupation-time
formula~\eqref{eq:occtime}, applied for each fixed
$\theta\in[0,1]$ with
$\Psi(t,y)=f_t\1_{(\xi-\varepsilon,\xi+\varepsilon)}(y)
/(2\varepsilon)$, we obtain
\begin{equation}\label{eq:interpolation:occ}
\cI^N_\varepsilon(f)=\int_0^1\frac1{2\varepsilon}
\int_{\xi-\varepsilon}^{\xi+\varepsilon}
\E\left[\int_0^T f_t\dd L_t^y(V^\theta)\right]\dd y\dd\theta.
\end{equation}
The spatial integral is measurable in $\theta$ since
it coincides with the corresponding expected time integral.
In particular,
\begin{equation*}
\cI^N_\varepsilon(1)=\int_0^1\frac1{2\varepsilon}
\int_{\xi-\varepsilon}^{\xi+\varepsilon}
\E[L_T^y(V^\theta)]\dd y\dd\theta.
\end{equation*}

\subsection{Bounds for the averaged local time}
Recall that $K=\usig\sqrt T+2BT$.

\begin{lemma}[Averaged local-time bounds]\label{lem:interpolation}
For every $\varepsilon>0$, the following assertions hold.
\begin{enumerate}
\item\label{it:interpolation:lower} The averaged local time satisfies the lower bound
\begin{equation*}
\cI^N_\varepsilon(1)\ge\gamma(|x_0-\xi|)-\left(1+\frac{BK}{\lsig^2}\right)\varepsilon, \quad \text{with} \quad \gamma(|x_0-\xi|)>0.
\end{equation*}
\item\label{it:interpolation:L2} The following second-moment estimate holds:
$
\E\left[\left(\int_0^T\varphi_t^\varepsilon\dd t\right)^2\right]\le4K^2.
$
\item\label{it:interpolation:legall} At any $(t,\omega)$ with $X_t(\omega)\neq Y_t^N(\omega)$,
\begin{equation*}
\varphi^\varepsilon_t\le\frac{\usig^2}{|X_t-Y^N_t|}
\left(\1_{\Sct}+\1_{\{|X_t-\xi|<\varepsilon\}}
+\1_{\{|Y^N_t-\xi|<\varepsilon\}}\right).
\end{equation*}
\end{enumerate}
\end{lemma}

\begin{proof}
Item~\ref{it:ito:space} of Lemma~\ref{lem:ito}
and Item~\ref{it:ito:gamma} of Lemma~\ref{lem:ito:lower}
give, for all $\theta\in[0,1]$ and $y\in\R$,
\begin{equation*}
\E[L^y_T(V^\theta)]
\geq\E[L^\xi_T(V^\theta)]
-2\left(1+\frac{BK}{\lsig^2}\right)|y-\xi|
\geq\gamma(|x_0-\xi|)
-2\left(1+\frac{BK}{\lsig^2}\right)|y-\xi|.
\end{equation*}
Since $\int_{\xi-\varepsilon}^{\xi+\varepsilon}
|y-\xi|\dd y=\varepsilon^2$,
\eqref{eq:interpolation:occ} (with $f\curvearrowleft1$)
yields $\cI^N_\varepsilon(1)\geq
\gamma(|x_0-\xi|)-(1+BK\lsig^{-2})\varepsilon$,
and Item~\ref{it:ito:positive} of Lemma~\ref{lem:ito:lower}
gives $\gamma(|x_0-\xi|)>0$.
This proves Item~\ref{it:interpolation:lower}.

Next, for every  $\theta\in[0,1]$ let us set
$\Xi(\theta)=\int_0^T
\1_{(\xi-\varepsilon,\xi+\varepsilon)}(V^\theta_t)
q^\theta_t/(2\varepsilon)\dd t$.
By Tonelli's theorem and Jensen's inequality,
\begin{equation*}
\left(\int_0^T\varphi^\varepsilon_t\dd t\right)^2
=\left(\int_0^1\Xi(\theta)\dd\theta\right)^2
\leq\int_0^1|\Xi(\theta)|^2\dd\theta.
\end{equation*}
The occupation-time formula~\eqref{eq:occtime},
Jensen's inequality, Tonelli's theorem and
Item~\ref{it:ito:second} of Lemma~\ref{lem:ito}
show that, for all $\theta\in[0,1]$,
\begin{equation*}
\E[|\Xi(\theta)|^2]
=\E\left[\left|\frac1{2\varepsilon}
\int_{\xi-\varepsilon}^{\xi+\varepsilon}
L^y_T(V^\theta)\dd y\right|^2\right]
\leq\frac1{2\varepsilon}
\int_{\xi-\varepsilon}^{\xi+\varepsilon}
\E[|L^y_T(V^\theta)|^2]\dd y\leq4K^2.
\end{equation*}
Another application of Tonelli's theorem proves
Item~\ref{it:interpolation:L2}.

Finally, let us prove Item~\ref{it:interpolation:legall}. Let us consider the notation $D=X-Y^N$ and let $t\in[0,T]$, $\omega\in\Omega$ be such that
 $D_t(\omega)\neq0$.
Moreover let $a:=X_t(\omega)$ and $d:=D_t(\omega)$. 
Since $V^\theta_t(\omega)=a-\theta d$ and $q^\theta_t(\omega)\le\usig^2$ for all
$\theta\in[0,1]$, we have
\begin{equation*}
\varphi^\varepsilon_t(\omega)\le\frac{\usig^2}{2\varepsilon}\Leb\left(\{\theta\in[0,1]\colon|a-\theta d-\xi|<\varepsilon\}\right)\le\frac{\usig^2}{2\varepsilon}\cdot\frac{2\varepsilon}{|d|}=\frac{\usig^2}{|D_t(\omega)|},
\end{equation*}
and $\varphi^\varepsilon_t(\omega)=0$ unless the segment between $X_t(\omega)$ and $Y^N_t(\omega)$ intersects
$(\xi-\varepsilon,\xi+\varepsilon)$. If this segment intersects $(\xi-\varepsilon,\xi+\varepsilon)$ while
$|X_t(\omega)-\xi|\ge\varepsilon$ and $|Y^N_t(\omega)-\xi|\ge\varepsilon$, then one of the numbers $X_t(\omega),Y^N_t(\omega)$ is at
most $\xi-\varepsilon$ and the other one is at least $\xi+\varepsilon$, so that $H(X_t(\omega))\neq H(Y^N_t(\omega))$, that is,
$(t,\omega)\in \Sct$. This proves Item~\ref{it:interpolation:legall} and completes the proof.
\end{proof}

The factor $1/|X_t-Y_t^N|$ in
Item~\ref{it:interpolation:legall} comes from the fact
that, under the affine map $\theta\mapsto V_t^\theta$,
the preimage in $[0,1]$ of an interval of length
$2\varepsilon$ has length at most
$2\varepsilon/|X_t-Y_t^N|$.
Combined with the occupation-time formula for $X-Y^N$,
this estimate explains the logarithmic term
in the proof of the main theorem.

\subsection{Local-time contributions at small error magnitudes}\label{subsec:core}

In this subsection we use the fluctuations
of the exact solution within each Euler step.  During each step the Euler scheme has frozen coefficients. In particular, we use the conditional
crossing estimate of Lemma~\ref{lem:noisefloor} to relate
the local-time contribution at small error magnitudes
to the occupation time of the error process.

From now on, let $r_N=\sqrt h(\ln N)^{3/4}$.
The choice of $r_N$ is motivated by the following
considerations.
First, since $r_N^2/h=(\ln N)^{3/2}$,
the Gaussian tails arising in the localization estimates
decay faster than any inverse power of $N$.
Second, the estimate of Lemma~\ref{lem:S2} will be
used in Section~\ref{sec:proofs} after division by $r_N$,
and
\begin{equation*}
\frac{\sqrt{\ln N/N}}{r_N}
=T^{-1/2}(\ln N)^{-1/4}\longrightarrow0.
\end{equation*}
Finally, the factor $r_N/\sqrt h=(\ln N)^{3/4}$
appearing in the following lemma is of lower order
than $\ln N$.

The following lemma provides the small-error estimate we use in the proof of the main theorem. 
Its constants, in particular $C_\eta$, are explicit in its proof.

\begin{lemma}[Small-error estimate]\label{lem:core}
For every $\eta>0$ there exist $C_\eta>0$ and $N_\eta\ge3$
such that, for $N\ge N_\eta$ and $\varepsilon 
\in (0,\sqrt h]$,
\begin{equation*}
\cI^N_\varepsilon\left(\1_{\{|X-Y^N|<r_N\}}\right)
\le C_\eta(\ln N)^{3/4}\left((1+LT)\cE_N+\kappa_N\right)
    +\eta+o_\eta(1),
\end{equation*}
where $o_\eta(1)$ is a deterministic non-negative
remainder, independent of $\varepsilon$, vanishing as $N\to\infty$.
\end{lemma}

\begin{proof}
Let us use the notation $D:=X-Y^N$. 
Fix $K_2\geq1$ and then choose
$K_1\geq\max\{2K_2,1+\usig\sqrt{2\ln2}\}$.
Assume that $N\geq3$ satisfies
$B\sqrt h\leq\min\{1,\usig/3\}$,
$4Bh\leq r_N$ and $12r_N\leq\rho$.
These three conditions do not involve $\eta$, and they hold for all sufficiently
large $N$, because $\sqrt h\to0$, $h/r_N=\sqrt h\,(\ln N)^{-3/4}\to0$ and $r_N\to0$
as $N\to\infty$. We let $N_\eta\geq3$ be such that they hold for all $N\geq N_\eta$.
Recall that the constant $p$ in
Lemma~\ref{lem:noisefloor} is given by
\begin{equation*}
p=\Phib\left(\frac{\sqrt2(K_1+2)}{\lsig}\right)
\left(1-2\Phib\left(\frac1\usig\right)\right)>0.
\end{equation*}
We give the estimates for fixed $K_1,K_2$ first,
and choose them in terms of $\eta$ at the end.

\textit{Step 1: Localization to grid points.}
Let $\varsigma:=2\sqrt2\,\usig$ and $C_V:=3\sqrt2\,\usig\,e^{1/\usig^2}$.
For $k=0,\ldots,N-1$, set 
$z_k:=X_{t_k}$, $x_k:=Y^N_{t_k}$, $d_k:=z_k-x_k$
and
$O_k:=\sup_{t\in[t_k,t_{k+1}]}|D_t-d_k|$.
Let $M$ be the martingale part of $D$, that is,
 $
M_t=\int_0^t \left(\sigma(X_s)-\sigma(Y^N_{\fl s})\right)\dd W_s.
$
Since
\begin{equation*}
O_k\leq 2Bh+
\sup_{t_k\leq s\leq t_{k+1}}|M_s-M_{t_k}|,
\end{equation*}
$2Bh\leq r_N/2$ and
$\langle M\rangle_{t_{k+1}}-\langle M\rangle_{t_k}
\leq\usig^2h$,
Item~\ref{it:expineq:two} of Lemma~\ref{lem:expineq}
gives
\begin{equation}\label{eq:core:tailO}
\P(O_k\geq r_N)
\leq 2\exp\left(-\frac{(\ln N)^{3/2}}{8\usig^2}\right).
\end{equation}
Moreover, since $Bh\leq\rho/12$,
Item~\ref{it:increments:tail} of
Lemma~\ref{lem:increments} gives
\begin{equation}\label{eq:core:tailU}
\P(|Y^N_t-Y^N_{\fl t}|\geq\rho/4)
\leq\exp\left(-\frac{\rho^2}{72\usig^2h}\right),
\qquad t\in[0,T].
\end{equation}

For $k\in\{0,\ldots,N-1\}$ let
\[J_k:=\int_0^1\exp\left(
-\frac{(V_{t_k}^\theta-\xi)^2}{\varsigma^2h}
\right)\dd\theta.
\]
For $0<\varepsilon\leq\sqrt h$, we have
\begin{equation}\label{eq:core:grid}
\cI^N_\varepsilon(\1_{\{|D|<r_N\}})
\leq C_V\sqrt h
\sum_{k=0}^{N-1}\E[\1_{\{|d_k|<2r_N\}}J_k] 
+3\sqrt2\,\usig\sqrt{TN}
\exp\left(-\frac{(\ln N)^{3/2}}{16\usig^2}\right).
\end{equation}
To verify this, fix $\theta\in[0,1]$ and
$y\in(\xi-\varepsilon,\xi+\varepsilon)$.
For $t\in[t_k,t_{k+1}]$, $|D_t|<r_N$ implies
either $|d_k|<2r_N$ or $O_k\geq r_N$.
Hence,\begin{equation*}
\begin{split}
&\E\left[\int_0^T\1_{\{|D_t|<r_N\}}\dd L^y_t(V^\theta)\right]\\
&\quad\leq\sum_{k=0}^{N-1}\E\left[\left(\1_{\{|d_k|<2r_N\}}+\1_{\{O_k\geq r_N\}}\right)
\left(L^y_{t_{k+1}}(V^\theta)-L^y_{t_k}(V^\theta)\right)\right].
\end{split}
\end{equation*}
By  the Cauchy--Schwarz inequality,
Item~\ref{it:steplt:second} of Lemma~\ref{lem:steplt}
and~\eqref{eq:core:tailO},
\begin{equation*}
\sum_k\E\left[\1_{\{O_k\geq r_N\}}
\left(L^y_{t_{k+1}}(V^\theta) -L^y_{t_k}(V^\theta)\right)\right]
\leq3\sqrt2\,\usig\sqrt{TN} \exp\left(-\frac{(\ln N)^{3/2}}{16\usig^2}\right).
\end{equation*}
For the remaining terms, since
$|y-\xi|\leq\sqrt h$ and $Bh\leq\sqrt h$, we have
\begin{align*}
\left((|V^\theta_{t_k}-y|-Bh)^+\right)^2
&\geq\left((|V^\theta_{t_k}-\xi|-2\sqrt h)^+\right)^2
\geq\frac{|V^\theta_{t_k}-\xi|^2}{2}-4h.
\end{align*}
Hence Item~\ref{it:steplt:conditional}
of Lemma~\ref{lem:steplt} gives
\begin{equation*}
\E\left[\left(L^y_{t_{k+1}}(V^\theta)
-L^y_{t_k}(V^\theta)\right)\mid\Fb_{t_k}\right]
\leq C_V\sqrt h
\exp\left(-\frac{(V^\theta_{t_k}-\xi)^2}
{\varsigma^2h}\right).
\end{equation*}
Since $\{|d_k|<2r_N\}\in\Fb_{t_k}$, integrating the resulting estimates in $\theta$ and $y$
using the representation~\eqref{eq:interpolation:occ}
proves~\eqref{eq:core:grid}.

\textit{Step 2: Three configurations of the grid points.}
For each $k\in\{0,\ldots,N-1\}$, consider the following
partition of $\Omega$ into $\Fb_{t_k}$-measurable sets:
\begin{align*}
\Omega_k^{(1)}
&=\{|z_k-\xi|\leq K_1\sqrt h\} \cup
\{|z_k-\xi|>K_1\sqrt h,\ H(z_k)\ne H(x_k)\},\\
\Omega_k^{(2)}
&=\{|z_k-\xi|>K_1\sqrt h,\ H(z_k)=H(x_k),\
|x_k-\xi|>K_2\sqrt h\},\\
\Omega_k^{(3)}
&=\{|z_k-\xi|>K_1\sqrt h,\ H(z_k)=H(x_k),\
|x_k-\xi|\leq K_2\sqrt h\}.
\end{align*}
We bound the three parts of the sum
in~\eqref{eq:core:grid}.

The three cases play different roles. In the first case,
the conditional crossing estimate converts the local-time
contribution into occupation of a small interval by the
error process.
This produces the factor $r_N/\sqrt h=(\ln N)^{3/4}$.
In the second case, all interpolated values at the grid
point are away from the interface, and Gaussian tails
make the contribution small when $K_2$ is large.
In the third case, only the Euler endpoint at the grid
point is close to the interface; the length of the
interpolation segment gives a small factor of order
$1/K_1$. We will therefore choose $K_2$ first and
then $K_1$.

\medskip\noindent
\emph{Case 1: $X_{t_k}$ is near $\xi$, or
$X_{t_k}$ and $Y^N_{t_k}$ are on opposite sides.}
Since $J_k\leq1$, Lemma~\ref{lem:noisefloor},
applied with $G\curvearrowleft\{|d_k|<2r_N\}$,
gives
\begin{equation*}
\begin{split}
&\sqrt h \sum_{k=0}^{N-1}
\E[\1_{\{|d_k|<2r_N\}}\1_{\Omega_k^{(1)}}J_k] 
\leq\frac{2}{p\sqrt h}
\sum_{k=0}^{N-1}\E\left[\1_{\{|d_k|<2r_N\}}
\int_{t_k}^{t_{k+1}}\1_{\Sfr}(s)\dd s\right].
\end{split}
\end{equation*}
For $s\in[t_k,t_{k+1}]$, $|d_k|<2r_N$ implies
either $|D_s|<3r_N$ or $O_k\geq r_N$.
Since $3r_N\leq\rho/4$,
Item~\ref{it:err:sep} of Lemma~\ref{lem:error} gives
\begin{equation*}
\begin{split}
\1_{\Sfr}(s)\1_{\{|D_s|<3r_N\}}
&\leq\frac{\1_{\{|D_s|<3r_N\}}}{\Delta^2}
\left(\sigma(X_s)-\sigma(Y^N_{\fl s})\right)^2 
+\1_{\{|Y^N_s-Y^N_{\fl s}|\geq\rho/4\}}.
\end{split}
\end{equation*}
By the quadratic-variation identity~\eqref{eq:err:qv},
the occupation-time formula~\eqref{eq:occ} and
Item~\ref{it:err:localtime} of Lemma~\ref{lem:error},
we have
\begin{align*}
&\E\left[\int_0^T\1_{\{|D_s|<3r_N\}}
\left(\sigma(X_s)-\sigma(Y^N_{\fl s})\right)^2
\dd s\right] 
=\E\left[\int_0^T\1_{\{|D_s|<3r_N\}}
\dd\langle D\rangle_s\right]
\\
&\quad
=\int_{-3r_N}^{3r_N}\E[L_T^z(D)]\dd z \leq 6r_N\left((1+LT)\cE_N+\kappa_N\right).
\end{align*}
Together with~\eqref{eq:core:tailO}
and~\eqref{eq:core:tailU}, this yields
\begin{align*}
&\sum_{k=0}^{N-1} \E\left[\1_{\{|d_k|<2r_N\}}
\int_{t_k}^{t_{k+1}}\1_{\Sfr}(s)\dd s\right]\\
&\quad\leq
\frac{6r_N}{\Delta^2}\left((1+LT)\cE_N+\kappa_N\right)
+T\exp\left(-\frac{\rho^2}{72\usig^2h}\right)+2T\exp\left(-\frac{(\ln N)^{3/2}}
{8\usig^2}\right).
\end{align*}

\medskip\noindent
\emph{Case 2: Both endpoints lie on the same side,
away from $\xi$.}
On $\Omega_k^{(2)}$, every point of the interpolation
segment has distance from $\xi$ at least equal to
that of the closer endpoint. Hence
\begin{equation*}
\1_{\Omega_k^{(2)}}J_k
\leq\sum_{Z\in\{X,Y^N\}}
\exp\left(-\frac{(Z_{t_k}-\xi)^2}{\varsigma^2h}\right)
\1_{\{|Z_{t_k}-\xi|>K_2\sqrt h\}}.
\end{equation*}
For $j=0,1,\ldots$, set
$I_j:=\{w\in\R\colon
j\sqrt h\leq|w-\xi|<(j+1)\sqrt h\}$.
Since $I_j$ is the union of at most two intervals
and $\Leb(I_j)=2\sqrt h$,
Lemma~\ref{lem:grid}, applied with $m\curvearrowleft2$,
gives, for $Z=X,Y^N$,
\begin{align*}
h \sum_{k=0}^{N-1} \P(Z_{t_k}\in I_j)
&\leq K_g\left(2\sqrt h
+4(2\usig\sqrt h+Bh)\right) 
\leq K_g(6+8\usig)\sqrt h,
\end{align*}
where $K_g:=4K/(3\lsig^2)$ and we have used
$B\sqrt h\leq1$.
Summing the Gaussian tails over
$j\geq\lfloor K_2\rfloor$ gives
\begin{equation*}
C_V\sqrt h \sum_{k=0}^{N-1}\E[\1_{\Omega_k^{(2)}}J_k]
\leq 2C_VK_g(6+8\usig)
\sum_{j=\lfloor K_2\rfloor}^\infty e^{-j^2/\varsigma^2}.
\end{equation*}

\medskip\noindent
\emph{Case 3: $Y^N_{t_k}$ is near $\xi$, but
$X_{t_k}$ is far away on the same side.}
On $\Omega_k^{(3)}$, we have
$|d_k|\geq(K_1-K_2)\sqrt h\geq K_1\sqrt h/2$.
Since $V^\theta_{t_k}=z_k-\theta d_k$,
a change of variables in the integral defining $J_k$
gives
\begin{equation*}
J_k
\leq\frac{\varsigma\sqrt h}{|d_k|}
\int_\R e^{-v^2}\dd v
\leq\frac{2\sqrt\pi\,\varsigma}{K_1}.
\end{equation*}
Since $\Omega_k^{(3)}\subseteq
\{|Y^N_{t_k}-\xi|\leq K_2\sqrt h\}$,
Lemma~\ref{lem:grid}, applied with
$I\curvearrowleft[\xi-K_2\sqrt h,\xi+K_2\sqrt h]$
and $m\curvearrowleft1$, gives
\begin{equation}\label{eq:core:O3}
C_V\sqrt h \sum_{k=0}^{N-1} \E[\1_{\Omega_k^{(3)}}J_k]
\leq\frac{2\sqrt\pi\,\varsigma C_VK_g}{K_1}
(2K_2+4\usig+2).
\end{equation}

\textit{Step 3: Choice of constants.}
Combining~\eqref{eq:core:grid} with the estimates
obtained in Cases~1--3 and using
$r_N/\sqrt h=(\ln N)^{3/4}$, we obtain
\begin{equation*}
\cI^N_\varepsilon(\1_{\{|D|<r_N\}})
\leq\frac{12C_V}{p\Delta^2}(\ln N)^{3/4}
\left((1+LT)\cE_N+\kappa_N\right)
+\Gamma(K_1,K_2)+R_N,
\end{equation*}
where
\begin{align}
&\Gamma(K_1,K_2)
=2C_VK_g(6+8\usig)
\sum_{j=\lfloor K_2\rfloor}^\infty e^{-j^2/\varsigma^2}
+\frac{2\sqrt\pi\,\varsigma C_VK_g}{K_1}
(2K_2+4\usig+2),\nonumber\\
&R_N=3\sqrt2\,\usig\sqrt{TN}
\exp\left(-\frac{(\ln N)^{3/2}}{16\usig^2}\right)
\label{eq:core:remainder}\\
&\qquad\qquad+\frac{2C_V\sqrt{TN}}p
\left[\exp\left(-\frac{\rho^2}{72\usig^2h}\right)
+2\exp\left(-\frac{(\ln N)^{3/2}}{8\usig^2}\right)\right].
\nonumber
\end{align}
For fixed $K_1,K_2$, $R_N\to0$ as $N \to \infty$.
Indeed, the logarithm of
$\sqrt N\exp(-c(\ln N)^{3/2})$ tends to $-\infty$
for every $c>0$, and the terms involving
$\exp(-c/h)$ vanish as well.

Choose $K_2\geq1$ so that the Gaussian series term
in $\Gamma(K_1,K_2)$ is at most $\eta/2$;
then choose
$K_1\geq\max\{2K_2,1+\usig\sqrt{2\ln2}\}$
so large that the other term is at most $\eta/2$.
With these choices, set
$C_\eta:=12C_V/(p\Delta^2)$ and
$o_\eta(1):=R_N$.
Since $R_N$ does not depend on $\varepsilon$,
the result follows.
\end{proof}

\subsection{Comparison with the local time of the exact solution}

The lower bound in Item~\ref{it:interpolation:lower}
of Lemma~\ref{lem:interpolation} is sufficient to obtain
a logarithmic lower bound for the Euler error with a
strictly positive constant.
The following comparison allows us to express the
asymptotic lower bound in terms of $\ell_T$, the expected local
time of the exact solution at the interface $\xi$.

\begin{lemma}[Comparison with the exact local time]\label{lem:compare}
Let $\ell_T=\E[L_T^\xi(X)]$. For all $a,\varepsilon>0$,
\begin{equation*}
\cI^N_\varepsilon(1)
\ge \ell_T
 -\frac12\left((1+LT)\cE_N+\kappa_N\right)
 -\frac{4BK}{\lsig^2}\,a
 -\frac{2BT\cE_N}{a}
-\left(1+\frac{BK}{\lsig^2}\right)\varepsilon.
\end{equation*}
\end{lemma}

\begin{proof}
For this proof, let $D:=X-Y^N$ and let us denote by 
$b_t^\theta=(1-\theta)\mu(X_t)+\theta\mu(Y^N_{\fl t})$ the drift of $V^\theta$.
Since $V^\theta_0=x_0$ and the stochastic integral $\int_0^T\sgn(V^\theta_s-y)((1-\theta)\sigma(X_s)+\theta\sigma(Y^N_{\fl s}))\dd W_s$
in Tanaka's formula has a bounded integrand and hence
expectation zero, \eqref{eq:tanaka} gives, for all
$\theta\in[0,1]$ and $y\in\R$,
\begin{equation}\label{eq:cmp:tanaka}
\E\left[L^y_T(V^\theta)\right]=\E\left[|V^\theta_T-y|\right]-|x_0-y|-\E\left[\int_0^T\sgn(V^\theta_s-y)\,b^\theta_s\dd s\right].
\end{equation}
In particular, with $\theta=0$ and $y=\xi$, we recover the expression for $\ell_T$ in Tanaka's formula.

To compare the local times, note that $V^\theta_T-X_T=-\theta D_T$, so for all $\theta\in[0,1]$, $y\in\R$
\begin{equation}\label{eq:cmp:terminal}
\left|\E\left[|V^\theta_T-y|\right]-\E\left[|X_T-y|\right]\right|\le\theta\,\E\left[|D_T|\right]\le\theta\,\cE_N.
\end{equation}
By Item~\ref{it:err:drift} of Lemma~\ref{lem:error}, for all $\theta\in[0,1]$,
\begin{equation}\label{eq:cmp:drift1}
\begin{split}
\E\left[\int_0^T|b^\theta_s-\mu(X_s)|\dd s\right]&=\theta\,\E\left[\int_0^T|\mu(Y^N_{\fl s})-\mu(X_s)|\dd s\right]
\le\theta\left(LT\cE_N+\kappa_N\right).
\end{split}
\end{equation}
Moreover, if $\sgn(V^\theta_s-y)\neq\sgn(X_s-y)$, then $y$ lies between $X_s$ and $V^\theta_s$, so that
$|X_s-y|\le|V^\theta_s-X_s|=\theta|D_s|\le|D_s|$. Hence $|\mu|\le B$, Item~\ref{it:ito:occupation} of Lemma~\ref{lem:ito} (applied to $X$
with $A\curvearrowleft[y-a,y+a]$), and Markov's inequality give for all $\theta\in[0,1]$, $y\in\R$
\begin{equation}\label{eq:cmp:drift2}
\begin{split}
&\E\left[\int_0^T\left|\sgn(V^\theta_s-y)-\sgn(X_s-y)\right|\,|\mu(X_s)|\dd s\right]
\le2B\,\E\left[\int_0^T\1_{\{|X_s-y|\le|D_s|\}}\dd s\right]\\
&\le2B\,\E\left[\int_0^T\1_{[y-a,y+a]}(X_s)\dd s\right]+2B\,\E\left[\int_0^T\1_{\{|D_s|>a\}}\dd s\right]\\
&\le\frac{4BK}{\lsig^2}\,a+\frac{2B}{a}\int_0^T\E\left[|D_s|\right]\dd s\le\frac{4BK}{\lsig^2}\,a+\frac{2BT\,\cE_N}{a}.
\end{split}
\end{equation}
Combining \eqref{eq:cmp:tanaka} for $\theta$ and for $\theta=0$ with \eqref{eq:cmp:terminal}, \eqref{eq:cmp:drift1}, and
\eqref{eq:cmp:drift2} shows for all $\theta\in[0,1]$, $y\in\R$
\begin{equation*}
\E\left[L^y_T(V^\theta)\right]\ge\E\left[L^y_T(X)\right]-\theta\left((1+LT)\cE_N+\kappa_N\right)-\frac{4BK}{\lsig^2}\,a-\frac{2BT\,\cE_N}{a}.
\end{equation*}
The asserted estimate follows from this, Item~\ref{it:ito:space} of Lemma~\ref{lem:ito} (applied to $X$ with $x\curvearrowleft y$,
$y\curvearrowleft\xi$), \eqref{eq:interpolation:occ} with $f \curvearrowleft 1$, $\int_0^1\theta\dd\theta=1/2$, and
$\int_{\xi-\varepsilon}^{\xi+\varepsilon}|y-\xi|\dd y=\varepsilon^2$.
\end{proof}

\section{Proofs of the main results and application to skew diffusions}\label{sec:proofs}

\subsection{Proofs of the main theorem and of the corollary on optimality}

\begin{proof}[Proof of Theorem~\ref{thm:intro}]
Throughout this proof, let $D:=X-Y^N$.
By Lemma~\ref{lem:ito:lower}, we have $\ell_T\geq\gamma(|x_0-\xi|)>0$, which proves Item~\ref{it:intro:lt}.
When $\mu=0$, $D$ is a martingale, so $t\mapsto\E[|D_t|]$ is non-decreasing and hence $\cE_N=\E[|D_T|]$. 
Moreover, Tanaka's formula~\eqref{eq:tanaka} gives $\ell_T=\E[|X_T-\xi|]-|x_0-\xi|$.
This proves Item~\ref{it:intro:driftless}.

It remains to prove Item~\ref{it:intro:liminf}.
We obtain a lower bound for $\cI^N_\varepsilon(1)$ in
terms of $\ell_T$ and an upper bound in terms of
$\cE_N$. The latter is obtained by distinguishing
three regimes according to the magnitude of $D$.

Fix $\eta>0$ and let $C_\eta$ and $N_\eta$ be as in
Lemma~\ref{lem:core}. 
We write $R_{\eta,N}$ for the
remainder $o_\eta(1)$ of that lemma. By its proof, $R_{\eta,N}$
is given by~\eqref{eq:core:remainder} for the constants $K_1$ and $K_2$
chosen there, and $R_{\eta,N}\to0$ as $N\to\infty$.
Recall that $B_N=(1+LT)\cE_N+\kappa_N$,
$\rho_0=\rho/4$, $r_N=\sqrt h(\ln N)^{3/4}$ and
$\kappa_N=LT(\usig\sqrt h+Bh)$.
From now on, let $N\geq N_\eta$ be so large that
$r_N<\rho_0$ and $Bh\leq\rho/12$. The second condition is all that
the derivation of~\eqref{eq:core:tailU} uses, so that this estimate is available.
Since $r_N<\rho_0$, the linearity of $\cI^N_\varepsilon$ gives,
for every $\varepsilon>0$,
\begin{equation}\label{eq:multiscale:decomposition}
\cI^N_\varepsilon(1)
=\cI^N_\varepsilon(\1_{\{|D|<r_N\}})
 +\cI^N_\varepsilon(\1_{\{r_N\le |D|<\rho_0\}}) +\cI^N_\varepsilon(\1_{\{|D|\ge\rho_0\}}).
\end{equation}
We estimate the three terms separately and use Lemma~\ref{lem:compare}
for a lower bound on $\cI^N_\varepsilon(1)$.

\textit{Step 1: Small errors.}
For $0<\varepsilon\le\sqrt h$, Lemma~\ref{lem:core} gives
\begin{equation}\label{eq:multiscale:small}
\cI^N_\varepsilon(\1_{\{|D|<r_N\}})
\le C_\eta(\ln N)^{3/4}B_N+\eta+R_{\eta,N}.
\end{equation}

\textit{Step 2: Large errors.}
For any $\varepsilon>0$, by the Cauchy--Schwarz inequality,
\begin{align*}
\cI^N_\varepsilon(\1_{\{|D|\geq\rho_0\}})
&\leq\E\left[
\1_{\{\sup_{t\in[0,T]}|D_t|\geq\rho_0\}}
\int_0^T\varphi_t^\varepsilon\dd t\right]\\
&\leq
\left(\P\left(\sup_{t\in[0,T]}|D_t|\geq\rho_0\right)\right)^{1/2}
\left(\E\left[\left(\int_0^T
\varphi_t^\varepsilon\dd t\right)^2\right]\right)^{1/2}.
\end{align*}
Hence, by Item~\ref{it:interpolation:L2}
of Lemma~\ref{lem:interpolation} and
Item~\ref{it:err:max} of Lemma~\ref{lem:error},
\begin{equation}\label{eq:multiscale:large}
\cI^N_\varepsilon(\1_{\{|D|\geq\rho_0\}})
\leq 2K\sqrt{\frac{B_N}{\rho_0}}.
\end{equation}

\textit{Step 3: Intermediate errors.} Define the bounded Borel function $g_N\colon\R\to[0,\infty)$ by
\[
g_N(z)=
\begin{cases}
|z|^{-1}, & r_N\leq |z|<\rho_0,\\
0, & \text{otherwise}.
\end{cases}
\]
For $\varepsilon>0$, Item~\ref{it:interpolation:legall}
of Lemma~\ref{lem:interpolation} gives
\begin{equation*}
\begin{split}
\cI^N_\varepsilon(\1_{\{r_N\leq|D|<\rho_0\}})
&\leq\usig^2\E\left[\int_0^T
g_N(D_s) \, \1_{\Sct}(s)\dd s\right]\\
&\qquad+\frac{\usig^2}{r_N}\E\left[\int_0^T
\left(\1_{\{|X_s-\xi|<\varepsilon\}}
+\1_{\{|Y^N_s-\xi|<\varepsilon\}}\right)\dd s\right].
\end{split}
\end{equation*}
By \eqref{eq:S1S}, it holds
\begin{equation*}
\begin{split}
\cI^N_\varepsilon(\1_{\{r_N\leq|D|<\rho_0\}})
&\leq\usig^2\E\left[\int_0^T
g_N(D_s) \, \1_{\Sfr}(s)\dd s\right]\\
&\qquad+\frac{\usig^2}{r_N}\E\left[\int_0^T
\left(\1_{\Sinc}(s)
+\1_{\{|X_s-\xi|<\varepsilon\}}
+\1_{\{|Y^N_s-\xi|<\varepsilon\}}\right)\dd s\right].
\end{split}
\end{equation*}
On $\{|D_s|<\rho_0,\ |Y^N_s-Y^N_{\fl s}|<\rho_0\}$,
$\1_{\Sfr}(s)\leq
\Delta^{-2}(\sigma(X_s)-\sigma(Y^N_{\fl s}))^2$
by Item~\ref{it:err:sep} of Lemma~\ref{lem:error}.
Distinguishing the cases
$|Y^N_s-Y^N_{\fl s}|<\rho_0$ and
$|Y^N_s-Y^N_{\fl s}|\geq\rho_0$ and using
\eqref{eq:err:qv}, we obtain
\begin{align*}
&\E\left[\int_0^T
g_N(D_s)\1_{\Sfr}(s)\dd s\right]\\
&\quad\leq\frac1{\Delta^2}\E\left[\int_0^T
g_N(D_s)
\dd\langle D\rangle_s\right]
+\frac1{r_N}\int_0^T
\P(|Y^N_s-Y^N_{\fl s}|\geq\rho_0)\dd s\\
&\quad\leq\frac1{\Delta^2}\E\left[\int_0^T
g_N(D_s)
\dd\langle D\rangle_s\right]
+\frac T{r_N}\exp\left(-\frac{\rho^2}{72\usig^2h}\right),
\end{align*}
where the last inequality follows
from~\eqref{eq:core:tailU}.
By the occupation-time formula~\eqref{eq:occ}
and Item~\ref{it:err:localtime} of Lemma~\ref{lem:error},
\begin{equation*}
\E\left[\int_0^T
g_N(D_s)
\dd\langle D\rangle_s\right]
=\int_{r_N\leq|z|<\rho_0} \frac{\E[L_T^z(D)]}{|z|}\dd z
\leq 2B_N\ln\frac{\rho_0}{r_N}.
\end{equation*}
Lemma~\ref{lem:S2} bounds
$\E[\int_0^T\1_{\Sinc}(s)\dd s]$,
and Item~\ref{it:ito:occupation} of Lemma~\ref{lem:ito}
(applied to $X$ and $Y^N$ with
$A\curvearrowleft(\xi-\varepsilon,\xi+\varepsilon)$)
bounds both endpoint terms. Altogether, we have
\begin{equation}\label{eq:multiscale:mid}
\begin{split}
&\cI^N_\varepsilon(\1_{\{r_N\leq|D|<\rho_0\}})
\leq\frac{2\usig^2}{\Delta^2}
\ln\frac{\rho_0}{r_N}\,B_N+R_N'
+\frac{4\usig^2K}{\lsig^2r_N}\varepsilon,\\
&R_N'=\frac{\usig^2}{r_N}
\left\{
\left[\frac{4K}{3\lsig^2}
\left((2\sqrt2+4)\usig\sqrt T+4BT\right)+T\right]
\sqrt{\frac{\ln N}{N}}
+T\exp\left(-\frac{\rho^2}{72\usig^2h}\right)
\right\}.
\end{split}
\end{equation}
Here $R_N'\to0$ as $N\to\infty$: its first term is of
order $(\ln N)^{-1/4}$, and the other one decays
exponentially in $N$.

\textit{Step 4: Conclusion.}
For $0<\varepsilon\le\sqrt h$, insert the estimates
\eqref{eq:multiscale:small}, \eqref{eq:multiscale:large}, and
\eqref{eq:multiscale:mid} into \eqref{eq:multiscale:decomposition}. 
Since $\cE_N>0$ by Item~\ref{it:err:positive}
of Lemma~\ref{lem:error}, we can apply
Lemma~\ref{lem:compare} with
$a\curvearrowleft\sqrt{\cE_N}$.
Letting $\varepsilon\searrow0$, we obtain
\begin{equation}\label{eq:multiscale:revised}
\begin{split}
\ell_T
&-\tfrac12 B_N
-\left(\frac{4BK}{\lsig^2}+2BT\right)\sqrt{\cE_N}\\
&\le\left[\frac{2\usig^2}{\Delta^2}
  \ln\frac{\rho_0}{r_N}
  +C_\eta(\ln N)^{3/4}\right] B_N
  +\eta+R_{\eta,N}+R_N'
  +2K\sqrt{\frac{B_N}{\rho_0}}.
\end{split}
\end{equation}
Here we have used the uniformity in $\varepsilon$
of the estimate in Lemma~\ref{lem:core} and the fact
that the terms proportional to $\varepsilon$
in Lemma~\ref{lem:compare}
and~\eqref{eq:multiscale:mid} vanish as
$\varepsilon\searrow0$.

Let $m=\liminf_{N\to\infty}(\ln N)\cE_N$.
If $m<\infty$, choose a subsequence along which
$(\ln N)\cE_N\to m$, so that $\cE_N\to0$.
Along this subsequence, $B_N\to0$ and
$(\ln N)B_N\to(1+LT)m$, since $\kappa_N\ln N\to0$,
and therefore $(\ln N)^{3/4}B_N\to0$.
Moreover, since
$\ln(\rho_0/r_N)=\tfrac12\ln N+\ln(\rho_0/\sqrt T)-\tfrac34\ln\ln N$,
\begin{equation*}
\frac{2\ln(\rho_0/r_N)}{\ln N}
\xrightarrow[N\to\infty]{}1.
\end{equation*}
Taking limits in \eqref{eq:multiscale:revised} along this subsequence yields
\begin{equation*}
\ell_T-\eta
\le\frac{\usig^2(1+LT)}{\Delta^2}m.
\end{equation*}
Since $\eta>0$ is arbitrary, we obtain
$m\geq\Delta^2\ell_T/(\usig^2(1+LT))$,
which also holds if $m=\infty$.
Consequently, there exists $c>0$ such that
$\cE_N\geq c/\ln N$ for all sufficiently large $N$.
Since $\cE_N>0$ for every $N\geq1$ by
Item~\ref{it:err:positive} of Lemma~\ref{lem:error},
decreasing $c$ if necessary gives the bound for all
$N\geq2$. This proves Item~\ref{it:intro:liminf}.
\end{proof}

\begin{remark}[An explicit finite-step bound]\label{rem:finite}
The proof of Theorem~\ref{thm:intro} also gives an
explicit non-asymptotic lower bound.
Let $c_0:=\gamma(|x_0-\xi|)$ and fix $\eta\in(0,c_0)$.
Choose $K_2$ and then $K_1$ as in the proof of
Lemma~\ref{lem:core}, so that $\Gamma(K_1,K_2)\leq\eta$.
Let $C_\eta$ and $R_{\eta,N}$ be the corresponding
constant and explicit remainder defined in the proof of
that lemma, with $R_{\eta,N}$ given by
\eqref{eq:core:remainder}.
Recall that $\rho_0=\rho/4$, 
$r_N=\sqrt h(\ln N)^{3/4}$, and $K=\usig\sqrt T+2BT$, and assume that $N\geq3$
satisfies $B\sqrt h\leq\min\{1,\usig/3\}$,
$4Bh\leq r_N$ and $12r_N\leq\rho$.
With $R_N'$ defined in~\eqref{eq:multiscale:mid}, put
\begin{align*}
&\Lambda_N=\frac{2\usig^2}{\Delta^2}
\ln\left(\frac{\rho_0}{r_N}\right)
+C_\eta(\ln N)^{3/4},\\
&a_N=(1+LT)\Lambda_N,\qquad
b=2K\sqrt{\frac{1+LT}{\rho_0}},\\
&d_N=\Lambda_N\kappa_N+\eta+R_{\eta,N}+R_N'
+2K\sqrt{\frac{\kappa_N}{\rho_0}}.
\end{align*}

Combining Item~\ref{it:interpolation:lower} of
Lemma~\ref{lem:interpolation} with
\eqref{eq:multiscale:decomposition} and the estimates
\eqref{eq:multiscale:small},
\eqref{eq:multiscale:large} and
\eqref{eq:multiscale:mid}, and letting
$\varepsilon\searrow0$, we obtain
\begin{equation*}
c_0\leq\Lambda_N B_N+\eta+R_{\eta,N}+R_N'
+2K\sqrt{\frac{B_N}{\rho_0}}.
\end{equation*}
Since $B_N=(1+LT)\cE_N+\kappa_N$ and
$\sqrt{x+y}\leq\sqrt x+\sqrt y$ for $x,y\geq0$,
we obtain $c_0-d_N\leq a_N\cE_N+b\sqrt{\cE_N}$.
Solving this quadratic inequality yields, whenever
$d_N<c_0$,
\begin{equation}\label{eq:explicit}
\cE_N\geq
\left(\frac{2(c_0-d_N)}
{\sqrt{b^2+4a_N(c_0-d_N)}+b}\right)^2.
\end{equation}

For every fixed choice of $\eta,K_1,K_2$ above,
$d_N\to\eta<c_0$ and
\begin{equation*}
a_N\sim\frac{\usig^2(1+LT)}{\Delta^2}\ln N.
\end{equation*}
Hence \eqref{eq:explicit} gives a strictly positive
lower bound for all sufficiently large $N$.
Its right-hand side is asymptotic to
$(c_0-\eta)\Delta^2/(\usig^2(1+LT)\ln N)$.

Since $C_\eta=12C_V/(p\Delta^2)$, where $C_V$ is
defined in the proof of Lemma~\ref{lem:core} and
$p$ in Lemma~\ref{lem:noisefloor}, the constant
$C_\eta$ may be very large.
Moreover, $R_{\eta,N}$ also involves the factor $1/p$.
The practical usefulness of this explicit bound
is therefore limited.
\end{remark}

\begin{proof}[Proof of Corollary~\ref{cor:intro}]
We check the assumptions of \cite[Theorem~2.4(ii)]{Tag23}.
For a function $f$ of bounded variation on $\R$,
let $V_f(y)$ denote its cumulative pointwise variation,
that is,
\begin{equation*}
V_f(y)=\sup_{m\ge1}\;\sup_{y_0<\cdots<y_m=y}
\sum_{j=1}^m|f(y_j)-f(y_{j-1})|.
\end{equation*}
The function $V_f$ is bounded and non-decreasing and
satisfies $|f(y)-f(x)|\leq|V_f(y)-V_f(x)|$
for all $x,y\in\R$.
In particular, 
$|\mu(x)-\mu(y)|\le|V_\mu(x)-V_\mu(y)|$ and
\begin{equation*}
|\sigma(x)-\sigma(y)|^2\le\usig\,|\sigma(x)-\sigma(y)|\le\usig\,|V_\sigma(x)-V_\sigma(y)|.
\end{equation*}
Here $|\sigma(x)-\sigma(y)|\le\usig$ follows from the positivity
and upper bound of $\sigma$. 
Thus Assumption~2.1(ii) in~\cite{Tag23} holds (with
$\beta\curvearrowleft1$, $f_b\curvearrowleft V_\mu$
and $f_\sigma\curvearrowleft\usig V_\sigma$).
Assumption~2.1(i) follows from our standing assumptions,
and Assumption~2.1(iii) holds since the coefficients
are time homogeneous.
Finally, 
\begin{equation*}
(x-y)(\mu(x)-\mu(y))\le L|x-y|^2,\qquad x,y\in\R.
\end{equation*}
Therefore condition~(ii) of Theorem~2.4 in~\cite{Tag23}
is satisfied, without requiring the integrability
of $\mu$ on $\R$. 
Pathwise uniqueness holds by \cite[Remark~2.2(ii)]{Tag23}. 
Hence \cite[Theorem~2.4(ii)]{Tag23} gives
\begin{equation*}
\sup_{t\in[0,T]}\E[|X_t-Y_t^N|]\le\frac{C}{\ln N},\qquad N\ge2.
\end{equation*}
Combining this with Item~\ref{it:intro:liminf} of Theorem~\ref{thm:intro} proves the corollary.
\end{proof}

\subsection{The special case of oscillating Brownian motion}

\begin{proof}[Proof of Corollary~\ref{cor:obm}]
The coefficient \eqref{eq:intro:obmdef} satisfies \eqref{eq:intro:coeff} for every $\rho>0$, with $\Delta=|\sigma_+-\sigma_-|$ and it is of bounded variation.
Since $\mu=0$, the standing assumptions hold with $B\curvearrowleft0$ and $L\curvearrowleft0$.
Corollary~\ref{cor:intro} and Item~\ref{it:intro:driftless} of Theorem~\ref{thm:intro} prove Item~\ref{it:obm:1}.
Items~\ref{it:intro:liminf} and~\ref{it:intro:driftless} of Theorem~\ref{thm:intro}
give the first inequality of Item~\ref{it:obm:2}.
The second one follows from Item~\ref{it:intro:lt} of Theorem~\ref{thm:intro}:
for $B\curvearrowleft0$ we have $\ct=T/2$ in Lemma~\ref{lem:ito:lower}, so that
$\gamma(|x_0-\xi|)$ is the maximum displayed in Item~\ref{it:obm:2}.

For $x_0=\xi$, the Lebesgue density of $X_T-\xi$ is
\begin{equation*}\label{eq:obm:density}
p_T(z)=\frac{2}{(\sigma_-+\sigma_+)\sqrt{2\pi T}}
\begin{cases}
\dfrac{\sigma_+}{\sigma_-}
 \exp\!\left(-\dfrac{z^2}{2\sigma_-^2T}\right),&z<0,\\[1ex]
\dfrac{\sigma_-}{\sigma_+}
 \exp\!\left(-\dfrac{z^2}{2\sigma_+^2T}\right),&z>0;
\end{cases}
\end{equation*}
see~\cite[Corollary~1]{KW78}.
Using $\int_0^\infty z\exp(-z^2/(2a^2T))\dd z=a^2T$
for $a>0$, we obtain
\begin{align*}
\E[|X_T-\xi|]
=\frac{2}{(\sigma_-+\sigma_+)\sqrt{2\pi T}}
 \left(\frac{\sigma_+}{\sigma_-}\sigma_-^2T
       +\frac{\sigma_-}{\sigma_+}\sigma_+^2T\right)
=\frac{2\sigma_-\sigma_+}{\sigma_-+\sigma_+}
  \sqrt{\frac{2T}{\pi}}.
\end{align*}
Applying Items~\ref{it:intro:liminf}
and~\ref{it:intro:driftless} of Theorem~\ref{thm:intro}
proves Item~\ref{it:obm:3}.
\end{proof}

The upper bound in Corollary~\ref{cor:obm} also follows
from \cite[Theorem~2.4(ii)]{NT17}, since the zero drift
is integrable on $\R$ and the piecewise constant
diffusion coefficient satisfies the regularity
assumptions of that theorem.
Thus the logarithmic upper bounds of both
\cite{NT17} and \cite{Tag23} are optimal for the
standard Euler--Maruyama scheme of oscillating Brownian motion.

\begin{remark}[An elementary polynomial lower bound for OBM] \label{rem:polybound}
Under the assumptions of Corollary~\ref{cor:obm},
there exists $c>0$ such that
\begin{equation*}
  \left(\E[|X_T-Y_T^N|^2]\right)^{1/2}
  \ge cN^{-1/4},
  \qquad N\ge 2.
\end{equation*}
Of course, this bound is weaker than the logarithmic
lower bound established above, but it admits a much
simpler direct proof, which relies on It\^o's isometry
and crossing probabilities near the interface.
\end{remark}

\begin{proof}
Let us consider the notation $h=T/N$, $t_k=kh$, and
$H=\1_{[\xi,\infty)}$.
Since the drift vanishes, It\^o's isometry yields
\begin{equation*}
\E[|X_T-Y_T^N|^2]
=\Delta^2\sum_{k=0}^{N-1}
\int_{t_k}^{t_{k+1}}
\P\left(H(X_s)\ne H(Y_{t_k}^N)\right)\,\dd s.
\end{equation*}
Let $M_u^{(k)}:=\int_{t_k}^{t_k+u}\sigma(X_s)\dd W_s$,
$u\in[0,h]$.
By Item~\ref{it:dds:2} of Lemma~\ref{lem:dds},
applied with $a,b\curvearrowleft\sqrt h$,
there exists $p>0$, independent of $N$ and $k$,
such that for every $u\in[h/2,h]$, 
\begin{equation*}
\min\left\{
\P(M_u^{(k)}>\sqrt h\mid\Fb_{t_k}),
\P(M_u^{(k)}<-\sqrt h\mid\Fb_{t_k})
\right\}\ge p.
\end{equation*}
Since $\mu=0$, we have $X_{t_k+u}=X_{t_k}+M_u^{(k)}$.
Hence, on $\{|X_{t_k}-\xi|\leq\sqrt h\}$, the event
$\{M_u^{(k)}<-\sqrt h\}$ implies $X_{t_k+u}<\xi$ and the event
$\{M_u^{(k)}>\sqrt h\}$ implies $X_{t_k+u}>\xi$.
Using the first event on $\{Y_{t_k}^N\geq\xi\}$ and the second one
on $\{Y_{t_k}^N<\xi\}$, both of which belong to $\Fb_{t_k}$,
we obtain, $\P$-a.s.,
\begin{equation*}
\P\left(H(X_{t_k+u})\ne H(Y_{t_k}^N)
       \mid\Fb_{t_k}\right)
\ge
p\,\1_{\{|X_{t_k}-\xi|\le\sqrt h\}}.
\end{equation*}
By the explicit transition densities of oscillating Brownian
motion (see \cite[Theorem~1]{KW78}), the density of
$X_t$ is bounded from below by a strictly positive constant
on each side of $\xi$ in the interval
$[\xi-\sqrt{T/2},\xi+\sqrt{T/2}]$, uniformly in $t\in[T/2,T]$.
Since $h=T/N\le T/2$ for $N\ge2$, there exists $c_0>0$,
independent of $N$ and $k$, such that
\begin{equation*}
\P\left(|X_{t_k}-\xi|\le\sqrt h\right)
\ge c_0\sqrt h,
\qquad t_k\in[T/2,T].
\end{equation*}
Taking expectations in the conditional probability estimate
above, we obtain, for $u\in[h/2,h]$ and $t_k\ge T/2$,
\begin{equation*}
\P\left(H(X_{t_k+u})\ne H(Y_{t_k}^N)\right)
\ge pc_0\sqrt h.
\end{equation*}
Since all the integrands in the expression of the squared
error are nonnegative, we may retain only the indices
$k=\lceil N/2\rceil,\ldots,N-1$ and integrate over the
second half of each corresponding time interval. Thus,
\begin{align*}
\E[|X_T-Y_T^N|^2]
&\ge \Delta^2
\sum_{k=\lceil N/2\rceil}^{N-1}
\int_{h/2}^{h}
\P\left(H(X_{t_k+u})\ne H(Y_{t_k}^N)\right)\,\dd u\\
&\ge \frac{\Delta^2pc_0}{2}
h^{3/2}\left\lfloor\frac{N}{2}\right\rfloor \ge \frac{\Delta^2pc_0T}{6}\sqrt h,
\end{align*}
where we have used $\lfloor N/2\rfloor\ge N/3$ for $N\ge2$
and $Nh=T$. Taking square roots and using $h=T/N$
proves the assertion with
$c=\Delta T^{3/4}\sqrt{{pc_0}/{6}}$.
\end{proof}


\subsection{Application to skew diffusions}\label{subsec:skew}

We retain the probabilistic framework of the standing
assumptions and the notation $T$ and $\xi$.
Let $y_0\in\R$ and $\alpha\in(0,1)$.
Let $b\colon\R\to\R$ be bounded and globally Lipschitz,
and let $a\colon\R\to(0,\infty)$ be bounded, Borel
measurable and bounded away from zero.
We consider any continuous $\Fb$-adapted solution $U$
of the SDE
\begin{equation}\label{eq:skew}
U_t=y_0+\int_0^t b(U_s)\dd s
+\int_0^t a(U_s)\dd W_s
+\frac{2\alpha-1}{2\alpha}L_t^\xi(U),
\qquad t\in[0,T].
\end{equation}
If $b=0$ and $a=1$, then $U$ is skew Brownian motion
with skew parameter $\alpha$ at $\xi$; see~\cite{HS81}.
The case $\alpha=1/2$ corresponds to an equation
without a local-time term.

Unlike for the It\^o processes considered in the
previous sections, the right, left and symmetric local
times of $U$ at $\xi$ do not necessarily coincide.
Indeed, by the occupation-time formula~\eqref{eq:occ},
setting $a_*:=\inf_{x\in\R}a(x)>0$, we have $\P$-a.s.
\begin{equation}\label{eq:skew:zerotime}
a_*^2\int_0^T\1_{\{U_s=\xi\}}\dd s
\leq\int_0^T\1_{\{U_s=\xi\}}a(U_s)^2\dd s=0.
\end{equation}
Thus the drift and martingale parts of $U$ vanish
when restricted to $\{U=\xi\}$.
Denoting by $L^{\xi,-}(U)$ and $L^{\xi,\mathrm{sym}}(U)$
the left and symmetric local times, respectively, and
using the fact that $\dd L_s^\xi(U)$ is supported on
$\{s\in[0,T]:U_s=\xi\}$, we have
\begin{equation*}
L_t^\xi(U)-L_t^{\xi,-}(U)
=2\int_0^t\1_{\{U_s=\xi\}}\dd U_s
=\frac{2\alpha-1}{\alpha}L_t^\xi(U).
\end{equation*}
Thus $L_t^{\xi,\mathrm{sym}}(U)=L_t^\xi(U)/(2\alpha)$,
and~\eqref{eq:skew} can equivalently be written with
$(2\alpha-1)L_t^{\xi,\mathrm{sym}}(U)$ in place of
its right local-time term; see also~\cite{Lej06}.

To remove the local-time term in~\eqref{eq:skew},
we use the classical transformation
(see, e.g.,~\cite{HS81,Maz26})
\begin{equation}\label{eq:skew:transform}
\lambda:=\frac{1-\alpha}{\alpha},\qquad
F(y):=\begin{cases}
y,&y<\xi,\\
\xi+\lambda(y-\xi),&y\geq\xi.
\end{cases}
\end{equation}
Set
\begin{equation}\label{eq:skew:coeff}
\mu(z):=\begin{cases}
b(F^{-1}(z)),&z<\xi,\\
\lambda b(F^{-1}(z)),&z\geq\xi,
\end{cases}
\qquad
\sigma(z):=\begin{cases}
a(F^{-1}(z)),&z<\xi,\\
\lambda a(F^{-1}(z)),&z\geq\xi.
\end{cases}
\end{equation}
As shown in the proof of Corollary~\ref{cor:skew}
below, $Z=F(U)$ solves the SDE
\begin{equation}\label{eq:skew:transformed}
Z_t=F(y_0)+\int_0^t\mu(Z_s)\dd s
+\int_0^t\sigma(Z_s)\dd W_s,
\qquad t\in[0,T].
\end{equation}
We approximate $U$ by $F^{-1}(Z^N)$, where $Z^N$
is the continuous Euler--Maruyama approximation
of~\eqref{eq:skew:transformed}, driven by the same
Brownian motion $W$.

\begin{corollary}\label{cor:skew}
Suppose that $b(\xi)=0$ and that there exist
$\Delta,\rho>0$ such that
\begin{equation}\label{eq:skew:separation}
\left|a(u)-\frac{1-\alpha}{\alpha}a(v)\right|
\geq\Delta,
\qquad \text{for all }\quad
u\in(\xi-\rho,\xi),\ v\in[\xi,\xi+\rho).
\end{equation}
Then:
\begin{enumerate}
\item\label{it:skew:lower}
There exists $c>0$ such that for every $N\geq2$,
\begin{equation*}
\sup_{t\in[0,T]}\E[|U_t-F^{-1}(Z^N_t)|]
\geq\frac{c}{\ln N}.
\end{equation*}

\item\label{it:skew:upper}
If, in addition, $b$ and $a$ are of bounded variation
on $\R$, then there exist $c,C>0$ such that for every
$N\geq2$,
\begin{equation*}
\frac{c}{\ln N}
\leq\sup_{t\in[0,T]}\E[|U_t-F^{-1}(Z^N_t)|]
\leq\frac{C}{\ln N}.
\end{equation*}

\item\label{it:skew:sbm}
In particular, if $b=0$, $a=1$ and $\alpha\neq1/2$,
then there exist $c,C>0$ such that for every $N\geq2$,
\begin{equation*}
\frac{c}{\ln N}
\leq\E[|U_T-F^{-1}(Z^N_T)|]
\leq\sup_{t\in[0,T]}\E[|U_t-F^{-1}(Z^N_t)|]
\leq\frac{C}{\ln N}.
\end{equation*}
\end{enumerate}
\end{corollary}

If $b=0$, the lower bound in Item~\ref{it:skew:lower}
also holds at terminal time, by
Items~\ref{it:intro:liminf} and~\ref{it:intro:driftless}
of Theorem~\ref{thm:intro} and
\eqref{eq:skew:bilip} below.

The assumption $b(\xi)=0$ ensures that $\mu$
is globally Lipschitz.

The relevant discontinuity for the convergence rate
of the transformed Euler scheme is that of
$\sigma$, rather than that of $a$.
If $a$ is continuous at $\xi$ and $\alpha\neq1/2$,
then the transformation creates a discontinuity
at $\xi$ and~\eqref{eq:skew:separation} holds for
some $\Delta,\rho>0$.
More generally, if $a$ has one-sided limits
$a_-,a_+$ at $\xi$ and $a(\xi)=a_+$,
then~\eqref{eq:skew:separation} holds for some
$\Delta,\rho>0$ if and only if
$\alpha a_-\neq(1-\alpha)a_+$.
In particular, the transformation may remove
the discontinuity of $a$ at $\xi$.

For instance, if $b=0$ and
$a=a_-\1_{(-\infty,\xi)}+a_+\1_{[\xi,\infty)}$,
the choice $\alpha=a_+/(a_-+a_+)$ yields
$\sigma=a_-$.
In this case, the continuous Euler scheme for
\eqref{eq:skew:transformed} is exact, and hence
$U=F^{-1}(Z^N)$ $\P$-a.s. for every $N\geq1$.

The bounded-variation assumption in
Item~\ref{it:skew:upper} is a sufficient condition
for the logarithmic upper bound.
This upper bound also holds under the more general
assumptions of~\cite[Theorem~2.4(ii)]{Tag23}
on the transformed coefficients.

\begin{proof}[Proof of Corollary~\ref{cor:skew}]
Set $Z:=F(U)$ and $c_\alpha:=(2\alpha-1)/(2\alpha)$.
Since $F(y)=y+(\lambda-1)(y-\xi)^+$,
Tanaka's formula gives
\begin{equation*}
Z_t=F(y_0)
+\int_0^t F'_-(U_s)b(U_s)\dd s
+\int_0^t F'_-(U_s)a(U_s)\dd W_s
+\left(c_\alpha+\frac{\lambda-1}{2}\right)L_t^\xi(U).
\end{equation*}
Here $F'_-(y)=1$ for $y\leq\xi$ and
$F'_-(y)=\lambda$ for $y>\xi$.
Since $c_\alpha+(\lambda-1)/2=0$, the local-time
term vanishes.
By~\eqref{eq:skew:zerotime}, we can replace the
values of the drift and diffusion integrands at
$\xi$ by those given in~\eqref{eq:skew:coeff}.
Hence $Z$ solves~\eqref{eq:skew:transformed}.

{\it Proof of Item~\ref{it:skew:lower}.}
Let $L_b$ be a Lipschitz constant of $b$.
On each side of $\xi$, $\mu$ has Lipschitz
constant $L_b$, since the factors $\lambda$ and
$\lambda^{-1}$ cancel on the right.
For $z<\xi\leq w$, since $b(\xi)=0$,
\begin{equation*}
|\mu(z)-\mu(w)|
\leq L_b(\xi-z)+L_b(w-\xi)=L_b|w-z|.
\end{equation*}
Hence $\mu$ is globally Lipschitz and is
bounded by $\max\{1,\lambda\}\|b\|_\infty$.
Moreover,
$\min\{1,\lambda\}a_*\leq\sigma
\leq\max\{1,\lambda\}\|a\|_\infty$.
By~\eqref{eq:skew:separation} and~\eqref{eq:skew:coeff},
the separation condition~\eqref{eq:intro:coeff}
holds with $\rho\curvearrowleft\min\{1,\lambda\}\rho$.
Thus the standing assumptions are satisfied
for~\eqref{eq:skew:transformed}, with
$x_0\curvearrowleft F(y_0)$.
We can therefore apply Item~\ref{it:intro:liminf}
of Theorem~\ref{thm:intro} to $(Z,Z^N)$.

Set $m:=\min\{1,\lambda^{-1}\}$ and
$M:=\max\{1,\lambda^{-1}\}$.
For all $z,w\in\R$,
\begin{equation}\label{eq:skew:bilip}
m|z-w|\leq|F^{-1}(z)-F^{-1}(w)|\leq M|z-w|.
\end{equation}
Since $U=F^{-1}(Z)$, the lower bound
in~\eqref{eq:skew:bilip} gives
\begin{equation*}
\sup_{t\in[0,T]}\E[|U_t-F^{-1}(Z^N_t)|]
\geq m\sup_{t\in[0,T]}\E[|Z_t-Z^N_t|],
\end{equation*}
which proves the assertion.

{\it Proof of Item~\ref{it:skew:upper}.}
If $b$ and $a$ are of bounded variation on $\R$,
then so are $\mu$ and $\sigma$,
since composition with the increasing function $F^{-1}$
and multiplication by the step function
$\1_{(-\infty,\xi)}+\lambda\1_{[\xi,\infty)}$
preserve bounded variation.
The assertion follows from Corollary~\ref{cor:intro}
and~\eqref{eq:skew:bilip}.

{\it Proof of Item~\ref{it:skew:sbm}.}
If $b=0$ and $a=1$, then $\mu=0$ and
$\sigma=\1_{(-\infty,\xi)}
+\lambda\1_{[\xi,\infty)}$.
Since $\alpha\neq1/2$, we have $\lambda\neq1$.
Applying Item~\ref{it:obm:1} of Corollary~\ref{cor:obm}
with $\sigma_-\curvearrowleft1$,
$\sigma_+\curvearrowleft\lambda$ and
$x_0\curvearrowleft F(y_0)$,
and using~\eqref{eq:skew:bilip}, we obtain
the assertion.
\end{proof}

\subsection*{Declaration of generative AI and AI-assisted technologies in the
manuscript preparation process}

During the preparation of this work, the authors used OpenAI's ChatGPT and Anthropic's Claude to improve the language and readability of the manuscript, to check the consistency of notation and cross-references, to verify bibliographic details, and to identify possible issues in the mathematical exposition.
The AI tools also helped improve the proof of the main result by suggesting alternative formulations of arguments and intermediate steps.
All suggestions and proposed revisions were critically reviewed by the authors. The authors independently verified all mathematical statements, proofs and references, made all final decisions regarding the manuscript, and assume full responsibility for its content.


\begin{thebibliography}{99}
\small


\bibitem{ALV23}
\textsc{Anagnostakis, A., Lejay, A., and Villemonais, D.}
General diffusion processes as  limit of time-space Markov chains.
\emph{Ann.\ Appl.\ Probab.\ 33}, 5 (2023), 3620--3651.

\bibitem{AKU16}
\textsc{Ankirchner, S., Kruse, T., and Urusov, M.}
Numerical approximation of irregular SDEs via Skorokhod embeddings.
\emph{J.\ Math.\ Anal.\ Appl.\ 440}, 2 (2016), 692--715.

\bibitem{BGNTW20}
\textsc{Bokil, V.~A., Gibson, N.~L., Nguyen, S.~L., Thomann, E.~A., and Waymire, E.~C.}
An Euler--Maruyama method for diffusion equations with discontinuous coefficients and a
family of interface conditions.
\emph{J.\ Comput.\ Appl.\ Math.\ 368} (2020), 112545.

\bibitem{DMR16}
\textsc{Dereudre, D., Mazzonetto, S., and Roelly, S.}
An explicit representation of the transition densities of the skew Brownian motion with
drift and two semipermeable barriers.
\emph{Monte Carlo Methods Appl.\ 22}, 1 (2016), 1--23.

\bibitem{DMR17}
\textsc{Dereudre, D., Mazzonetto, S., and Roelly, S.}
Exact simulation of Brownian diffusions with drift admitting jumps.
\emph{SIAM J.\ Sci.\ Comput.\ 39}, 3 (2017), A711--A740.

\bibitem{DC22}
\textsc{Ding, K., and Cui, Z.}
A general framework to simulate diffusions with discontinuous coefficients and local
times.
\emph{ACM Trans.\ Model.\ Comput.\ Simul.\ 32}, 4 (2022), Article 22, 1--29.

\bibitem{Ell24}
\textsc{Ellinger, S.}
Sharp lower error bounds for strong approximation of SDEs with piecewise Lipschitz
continuous drift coefficient.
\emph{J.\ Complexity 81} (2024), 101822.

\bibitem{EL07}
\textsc{\'Etor\'e, P., and Lejay, A.}
A Donsker theorem to simulate one-dimensional processes with measurable coefficients.
\emph{ESAIM Probab.\ Stat.\ 11} (2007), 301--326.

\bibitem{EM13}
\textsc{\'Etor\'e, P., and Martinez, M.}
Exact simulation of one-dimensional stochastic differential
equations involving the local time at zero of the unknown
process.
\emph{Monte Carlo Methods Appl.\ 19}, 1 (2013), 41--71.

\bibitem{EM14}
\textsc{\'Etor\'e, P., and Martinez, M.}
Exact simulation for solutions of one-dimensional stochastic
differential equations with discontinuous drift.
\emph{ESAIM Probab.\ Stat.\ 18} (2014), 686--702.

\bibitem{GJS17}
\textsc{Gerencs\'er, M., Jentzen, A., and Salimova, D.}
On stochastic differential equations with arbitrarily slow convergence rates for strong
approximation in two space dimensions.
\emph{Proc.\ R.\ Soc.\ A 473}, 2207 (2017), 20170104.

\bibitem{GR11}
\textsc{Gy\"ongy, I., and R\'asonyi, M.}
A note on Euler approximations for SDEs with H\"older continuous diffusion coefficients.
\emph{Stochastic Process.\ Appl.\ 121}, 10 (2011), 2189--2200.

\bibitem{HS81}
\textsc{Harrison, J.~M., and Shepp, L.~A.}
On skew Brownian motion.
\emph{Ann.\ Probab.\ 9}, 2 (1981), 309--313.

\bibitem{HHM19}
\textsc{Hefter, M., Herzwurm, A., and M\"uller-Gronbach, T.}
Lower error bounds for strong approximation of scalar SDEs with non-Lipschitzian
coefficients.
\emph{Ann.\ Appl.\ Probab.\ 29}, 1 (2019), 178--216.

\bibitem{HJ19}
\textsc{Hefter, M., and Jentzen, A.}
On arbitrarily slow convergence rates for strong numerical approximations of
Cox--Ingersoll--Ross processes and squared Bessel processes.
\emph{Finance Stoch.\ 23}, 1 (2019), 139--172.

\bibitem{JMGY16}
\textsc{Jentzen, A., M\"uller-Gronbach, T., and Yaroslavtseva, L.}
On stochastic differential equations with arbitrary slow convergence rates for strong
approximation.
\emph{Commun.\ Math.\ Sci.\ 14}, 6 (2016), 1477--1500.

\bibitem{KS91}
\textsc{Karatzas, I., and Shreve, S.~E.}
\emph{Brownian Motion and Stochastic Calculus}, 2nd ed. Graduate Texts in Mathematics 113.
Springer, New York, 1991.

\bibitem{KW78}
\textsc{Keilson, J., and Wellner, J.~A.}
Oscillating Brownian motion.
\emph{J.\ Appl.\ Probab.\ 15}, 2 (1978), 300--310.

\bibitem{KP92}
\textsc{Kloeden, P.~E., and Platen, E.}
\emph{Numerical Solution of Stochastic Differential Equations}. Applications of
Mathematics 23. Springer, Berlin, 1992.

\bibitem{LeG84}
\textsc{Le Gall, J.-F.}
One-dimensional stochastic differential equations involving the local times of the unknown
process. In \emph{Stochastic Analysis and Applications (Swansea, 1983)}, Lecture Notes in
Math.\ 1095. Springer, Berlin, 1984, pp.~51--82.

\bibitem{Lej06}
\textsc{Lejay, A.}
On the constructions of the skew Brownian motion.
\emph{Probab.\ Surv.\ 3} (2006), 413--466.

\bibitem{LLP19}
\textsc{Lejay, A., Len\^otre, L., and Pichot, G.}
An exponential timestepping algorithm for diffusion with discontinuous coefficients.
\emph{J.\ Comput.\ Phys.\ 396} (2019), 888--904.

\bibitem{LM06}
\textsc{Lejay, A., and Martinez, M.}
A scheme for simulating one-dimensional diffusion processes with discontinuous
coefficients.
\emph{Ann.\ Appl.\ Probab.\ 16}, 1 (2006), 107--139.

\bibitem{LP12}
\textsc{Lejay, A., and Pichot, G.}
Simulating diffusion processes in discontinuous media: a numerical scheme with constant
time steps.
\emph{J.\ Comput.\ Phys.\ 231}, 21 (2012), 7299--7314.

\bibitem{Mar55}
\textsc{Maruyama, G.}
Continuous Markov processes and stochastic equations.
\emph{Rend.\ Circ.\ Mat.\ Palermo (2) 4} (1955), 48--90.

\bibitem{Maz26}
\textsc{Mazzonetto, S.}
Rates of convergence to the local time of oscillating and skew Brownian motion.
\emph{Bernoulli 32}, 1 (2026), 567--589.

\bibitem{MN25}
\textsc{Mickel, A., and Neuenkirch, A.}
On the convergence order of the Euler scheme for scalar SDEs with H\"older-type diffusion
coefficients.
\emph{J.\ Math.\ Anal.\ Appl.\ 542}, 1 (2025), 128788.

\bibitem{MGY20}
\textsc{M\"uller-Gronbach, T., and Yaroslavtseva, L.}
On the performance of the Euler--Maruyama scheme for SDEs with discontinuous drift
coefficient.
\emph{Ann.\ Inst.\ Henri Poincar\'e Probab.\ Stat.\ 56}, 2 (2020), 1162--1178.

\bibitem{MGY22}
\textsc{M\"uller-Gronbach, T., and Yaroslavtseva, L.}
A strong order $3/4$ method for SDEs with discontinuous drift coefficient.
\emph{IMA J.\ Numer.\ Anal.\ 42}, 1 (2022), 229--259.

\bibitem{MGY23}
\textsc{M\"uller-Gronbach, T., and Yaroslavtseva, L.}
Sharp lower error bounds for strong approximation of SDEs
with discontinuous drift coefficient by coupling of noise.
\emph{Ann.\ Appl.\ Probab.\ 33}, 2 (2023), 1102--1135.

\bibitem{NT17}
\textsc{Ngo, H.-L., and Taguchi, D.}
Strong convergence for the Euler--Maruyama approximation of stochastic differential equations with discontinuous coefficients.
\emph{Statist.\ Probab.\ Lett.\ 125} (2017), 55--63.

\bibitem{RY99}
\textsc{Revuz, D., and Yor, M.}
\emph{Continuous Martingales and Brownian Motion}, 3rd ed. Grundlehren der mathematischen Wissenschaften 293. Springer, Berlin, 1999.

\bibitem{Tag23}
\textsc{Taguchi, D.}
On the strong convergence rate for the Euler--Maruyama scheme of one-dimensional SDEs with
irregular diffusion coefficient and local time.
\emph{J.\ Complexity 74} (2023), 101695.

\bibitem{YW71}
\textsc{Yamada, T., and Watanabe, S.}
On the uniqueness of solutions of stochastic differential equations.
\emph{J.\ Math.\ Kyoto Univ.\ 11} (1971), 155--167.


\end{thebibliography}
\end{document}